\documentclass[11pt,reqno]{amsart}

\usepackage{amsmath,amssymb,amsthm,amsfonts}
\usepackage{geometry}
\usepackage{hyperref}
\usepackage{enumitem}

\hypersetup{
    colorlinks=true,
    linkcolor=blue,
    citecolor=blue,
    urlcolor=blue
}

\newtheorem{theorem}{Theorem}[section]
\newtheorem{proposition}[theorem]{Proposition}
\newtheorem{lemma}[theorem]{Lemma}

\theoremstyle{definition}

\theoremstyle{remark}
\newtheorem{remark}[theorem]{Remark}

\newcommand{\R}{\mathbb{R}}

\newcommand{\pa}{\partial}
\newcommand{\eps}{\varepsilon}
\newcommand{\norm}[1]{\left\| #1 \right\|}

\newcommand{\inner}[2]{\left\langle #1, #2 \right\rangle}

\numberwithin{equation}{section}
\title[Global Quintic Neumann Wave in the Friedlander Model]{Global Well-Posedness for the Quintic Neumann Wave Equation in the 3D Friedlander Model}

\author{Len Meas}
\address{Department of Mathematics, Royal University of Phnom Penh, Phnom Penh, Cambodia}
\email{meas.len@rupp.edu.kh}


\begin{document}

\begin{abstract}
We establish global-in-time well-posedness in the energy space $\mathcal{H}^1_N(\Omega) \times L^2(\Omega)$ for the defocusing energy-critical quintic nonlinear wave equation with homogeneous Neumann boundary conditions in the three-dimensional Friedlander cylindrical model $\Omega = \big\{ \mathbf{x} = (x, y, z) \in \mathbb{R}^3 : x \geq 0, \; (y, z) \in \mathbb{R}^2 \big\}$ equipped with $\Delta = \partial_x^2 + (1+x)\partial_y^2 + \partial_z^2$, which serves as the canonical normal form for cylindrical convex boundaries. The proof combines sharp dispersive and Strichartz estimates without loss of derivatives \cite{Meas2026Neumann}, $L^p$ Neumann elliptic regularity, localized Morawetz multiplier arguments, and boundary trace estimates adapted from Burq, Lebeau, and Planchon \cite{BLP2008} and Burq and Planchon \cite{BP2009}.
\end{abstract}

\maketitle

\section{Introduction and Main Result}

In this paper, we establish large-data, global-in-time well-posedness in the energy space for the Cauchy--Neumann problem associated with the defocusing, energy-critical quintic nonlinear wave equation in the three-dimensional Friedlander cylindrical convex model:
\begin{equation}\label{eq:NLW}
\begin{cases}
(\partial_t^2 - \Delta) u + u^5 = 0 & \text{in}\,\,\, \mathbb{R}_t \times \Omega, \\
\partial_\nu u\big|_{\mathbb{R}_t \times \partial\Omega} = 0, \\
(u, \partial_t u)\big|_{t=0} = (u_0, u_1) \in \mathcal{H}^1_N(\Omega) \times L^2(\Omega),
\end{cases}
\end{equation}
where $\partial_\nu$ denotes the outward unit normal derivative along $\partial\Omega$.

\subsection{Geometric Setting: The Friedlander Cylindrical Convex Model}
Following \cite{Meas2023, Meas2024, Meas2026Neumann}, we work in the three-dimensional Friedlander cylindrical half-space
\[
\Omega := \big\{ \mathbf{x} = (x, y, z) \in \mathbb{R}^3 : x \geq 0, \; (y, z) \in \mathbb{R}^2 \big\}, \quad \partial\Omega = \{x = 0\},
\]
with outward unit normal $\nu = -\partial_x$ (so that $\partial_\nu u = -\partial_x u$), equipped with the Friedlander-type cylindrical operator
\begin{equation}\label{eq:friedlander_op}
\Delta := \partial_x^2 + (1+x)\partial_y^2 + \partial_z^2.
\end{equation}
This operator arises as the canonical normal form capturing the principal boundary geometry of a cylindrical convex domain: the boundary is strictly convex in the transverse $(x,y)$-plane while remaining flat along the axial $z$-direction. This anisotropic curvature degeneracy--in which strict convexity in the transverse $y$-direction coexists with vanishing curvature along the flat axial $z$-direction, unlike in strictly convex geometries \cite{ILP2014, ILLP2023}--generates angle-dependent families of grazing rays and high-order caustics (such as cusps and swallowtails) that preclude any direct reduction to either flat Euclidean space or uniformly curved boundaries.

Sufficiently regular solutions to \eqref{eq:NLW} conserve the scale-invariant total energy
\begin{equation}\label{eq:energy}
E(u(t)) := \frac{1}{2} \int_\Omega \Big( |\partial_t u(t, \mathbf{x})|^2 + |\nabla_g u(t, \mathbf{x})|^2 \Big) \, d\mathbf{x} + \frac{1}{6} \int_\Omega |u(t, \mathbf{x})|^6 \, d\mathbf{x} = E(u(0)),
\end{equation}
where $d\mathbf{x} = dx\,dy\,dz$ denotes the Lebesgue measure on $\Omega$, and
\[
|\nabla_g u|^2 := |\partial_x u|^2 + (1+x)|\partial_y u|^2 + |\partial_z u|^2
\]
is the gradient quadratic form associated with \eqref{eq:friedlander_op} and its dual Riemannian metric $g = dx^2 + (1+x)^{-1}dy^2 + dz^2$.

\subsection{Historical Context and Prior Results}

The large-data global well-posedness and scattering theory for the defocusing, energy-critical quintic wave equation on Euclidean space $\mathbb{R}^3$ without boundary originates in the foundational works of Struwe \cite{Struwe1988} in the radially symmetric case and Grillakis \cite{Grillakis1990} for general smooth data, subsequently extended to the full energy space $H^1(\mathbb{R}^3) \times L^2(\mathbb{R}^3)$ by Shatah and Struwe \cite{SS1993, SS1994} via global Strichartz estimates and Morawetz-type potential energy nonconcentration.

Extending this theory to domains $\Omega \subset \mathbb{R}^3$ with boundary presents substantial analytical difficulties: boundary reflections alter dispersive decay, invalidate global Euclidean scaling, and prevent the direct use of global-in-time Strichartz estimates. In a seminal breakthrough, Burq, Lebeau, and Planchon \cite{BLP2008} established large-data global well-posedness in $H^1_0(\Omega) \times L^2(\Omega)$ for the defocusing quintic wave equation with homogeneous Dirichlet boundary conditions on arbitrary smooth bounded domains. Relying on the sharp local-in-time Strichartz estimates of Blair, Smith, and Sogge \cite{BSS2009}, they combined $L^p$ elliptic regularity with localized Morawetz multiplier identities to rule out potential energy concentration at light-cone vertices. Shortly thereafter, Burq and Planchon \cite{BP2009} overcame the absence of boundary vanishing under homogeneous Neumann conditions by introducing normal cutoff vector fields to control non-zero boundary traces in the Morawetz identity, thereby proving global well-posedness in $H^1(\Omega) \times L^2(\Omega)$ for smooth bounded domains (and non-trapping exteriors).

In geometries where the boundary is strictly convex (gliding rays), whispering-gallery modes and caustics produce sharp dispersive losses compared to flat space. Optimal dispersive and Strichartz estimates inside strictly convex domains were developed in a comprehensive series of works by Ivanovici, Lebeau, and Planchon \cite{ILP2014} and Ivanovici, Lascar, Lebeau, and Planchon \cite{ILLP2023} (see also \cite{ISS2026} for recent advances on dispersive bounds in curved boundary settings).

Cylindrical convex geometries sit in a delicate intermediate regime: the boundary curves strictly in the transverse $(x,y)$-plane while remaining flat along the axial $z$-direction. This mixed curvature structure generates degenerate grazing rays and higher-order caustics (including cusps and swallowtails) that prevent a direct reduction to either the strictly convex or flat Euclidean settings. For the 3D Friedlander cylindrical convex model with Dirichlet boundary conditions, sharp dispersive estimates, optimal Strichartz estimates, and large-data global well-posedness for the energy-critical quintic wave equation were established in \cite{Meas2023, Meas2024, MeasDirichletGWP}. For homogeneous Neumann boundary conditions, the linear dispersive decay, derivative-loss-free Strichartz estimates, and local-in-time well-posedness were recently proved in \cite{Meas2026Neumann} by combining an Airy--Poisson summation formula with Bessel asymptotics to handle the Neumann boundary reflection without derivative loss. The present paper completes this program by establishing large-data, global-in-time well-posedness in the energy space for the Cauchy--Neumann problem \eqref{eq:NLW}.

\subsection{Main Result}
Building on the linear dispersive estimates, derivative-loss-free Strichartz inequalities, and local-in-time well-posedness established in \cite{Meas2026Neumann}, we upgrade the small-data and local theory to large-data global well-posedness in the energy space. Let $\mathcal{H}_N^1(\Omega)$ denote the completion of $C_c^\infty(\overline{\Omega})$ under the adapted energy norm
\begin{align*}
\|f\|_{\mathcal{H}_N^1(\Omega)}^2 &:= \|f\|_{L^2(\Omega)}^2 + \int_\Omega |\nabla_g f(\mathbf{x})|^2 \, d\mathbf{x} \\&= \|f\|_{L^2(\Omega)}^2 + \|\partial_x f\|_{L^2(\Omega)}^2 + \|(1+x)^{1/2}\partial_y f\|_{L^2(\Omega)}^2 + \|\partial_z f\|_{L^2(\Omega)}^2.
\end{align*}

\begin{theorem}[Large-Data Global Well-Posedness]\label{thm:main}
Let $\Omega = \{ \mathbf{x} = (x,y,z) \in \mathbb{R}^3 : x \geq 0, \; (y,z) \in \mathbb{R}^2 \}$ be the three-dimensional Friedlander cylindrical convex model equipped with the operator \eqref{eq:friedlander_op} and homogeneous Neumann boundary conditions on $\partial\Omega = \{x = 0\}$. For any initial data $(u_0, u_1) \in \mathcal{H}_N^1(\Omega) \times L^2(\Omega)$, there exists a unique global-in-time solution
\[
u \in C^0(\mathbb{R}; \mathcal{H}_N^1(\Omega)) \cap C^1(\mathbb{R}; L^2(\Omega)) \cap L^5_{\mathrm{loc}}(\mathbb{R}; L^{10}(\Omega))
\]
to the Cauchy--Neumann problem \eqref{eq:NLW}. Moreover, the solution satisfies the energy identity
\begin{equation}\label{eq:energy}
E(u(t)) = E(u(0)), \quad \forall \, t \in \mathbb{R},
\end{equation}
and the data-to-solution map $(u_0, u_1) \mapsto (u(t), \partial_t u(t))$ is continuous from $\mathcal{H}_N^1(\Omega) \times L^2(\Omega)$ into $C^0([-T, T]; \mathcal{H}_N^1(\Omega) \times L^2(\Omega))$ for every $T > 0$.
\end{theorem}

\subsection{Key Analytical Challenges: Dirichlet versus Neumann Geometry}
Ruling out finite-time blowup at a backward light-cone vertex $(T^*, \mathbf{x}_0) \in \mathbb{R} \times \overline{\Omega}$ under homogeneous Neumann boundary conditions requires overcoming three distinct analytical obstacles:
\begin{enumerate}
    \item \textbf{Non-vanishing Boundary Traces in the Morawetz Identity:} In contrast to the Dirichlet problem—where $u$, $\partial_t u$, and tangential derivatives vanish identically on $\partial\Omega$—the Neumann condition $\partial_\nu u = 0$ leaves non-zero boundary traces of $\partial_t u$, the tangential gradient $\nabla_{\mathrm{tan}} u = (\partial_y u, \partial_z u)$, and the potential energy density $|u|^6$. Adapting the multiplier strategy of Burq and Planchon \cite{BP2009}, we couple the localized Morawetz identity with a normal cutoff vector field $Z = \chi(x)\partial_x$, exploiting the fact that the cylindrical weight flattens to $1+x = 1$ along $\partial\Omega = \{x=0\}$.
    \item \textbf{Anisotropic Metric Commutators and Unbounded Geometry:} The variable coefficient $(1+x)$ in \eqref{eq:friedlander_op} breaks Euclidean dilation invariance and generates bulk commutator errors $[\Delta, X]$ and $[\Delta, Z]$ in the multiplier identities. These anisotropic commutators must be isolated on truncated backward light cones $C_{t_1}^{t_2}$ and controlled uniformly by $\mathcal{O}(|t_1|)E(u(0))$ as $t_1 \to 0^-$, while finite speed of propagation is used to localize away from spatial infinity $x \to +\infty$.
    \item \textbf{Fractional Neumann Regularity via Elliptic Interpolation:} Bridging local $L^6$-nonconcentration on light-cone time slices with the global $L^5_t L^{10}_{\mathbf{x}}$ Strichartz norm requires establishing the fractional Sobolev bounds $u \in L^5_{\mathrm{loc}}(I; W^{3/10, 5}_{\mathrm{loc}}(\overline{\Omega})) \cap L^4_{\mathrm{loc}}(I; W^{1/4, 6}_{\mathrm{loc}}(\overline{\Omega}))$. Because $(1+x)$ grows linearly as $x \to +\infty$, global elliptic estimates fail; instead, we localize onto bounded subdomains and combine Agmon--Douglis--Nirenberg $L^p$ Neumann elliptic regularity with complex interpolation below the Neumann trace threshold.
\end{enumerate}

\subsection{Novelty and Contributions}
This work completes the large-data global well-posedness program for defocusing energy-critical wave equations in three-dimensional cylindrical convex models initiated in \cite{Meas2023, Meas2024, MeasDirichletGWP, Meas2026Neumann}. Specifically, our main contributions are threefold:
\begin{enumerate}
    \item \textbf{Large-Data Global Well-Posedness in a Degenerate-Curvature Neumann Model:} We prove the first large-data global existence, uniqueness, and continuous dependence result (Theorem~\ref{thm:main}) for the defocusing quintic wave equation with homogeneous Neumann boundary conditions in the 3D Friedlander cylindrical convex model, capturing the grazing caustics (cusps and swallowtails) induced by vanishing axial curvature \cite{BLP2008, BP2009, ISS2026}.
    \item \textbf{Localized Fractional Neumann Regularity Below the Trace Threshold:} By pairing finite speed of propagation localization with Agmon--Douglis--Nirenberg $L^p$ Neumann elliptic estimates and Seeley's complex interpolation strictly below the Neumann trace threshold ($s = \frac{3}{10} < 1 + \frac{1}{5}$ and $s = \frac{1}{4} < 1 + \frac{1}{6}$), we overcome the unbounded growth of $(1+x)$ and upgrade local solutions to $u \in L^5_{\mathrm{loc}}((-T_-, T_+); W^{3/10, 5}_{\mathrm{loc}}(\overline{\Omega})) \cap L^4_{\mathrm{loc}}((-T_-, T_+); W^{1/4, 6}_{\mathrm{loc}}(\overline{\Omega}))$.
    \item \textbf{Cylindrical Morawetz Identity and Boundary Trace Absorption:} We establish an explicit localized Morawetz identity for the Friedlander operator \eqref{eq:friedlander_op}, proving that the radial metric commutator produces a single controllable bulk error bounded by $\mathcal{O}(|t_1|^2) E(u(0))$ and that the induced flat boundary metric on $\partial\Omega = \{x=0\}$ allows all non-vanishing Neumann boundary traces to be absorbed cleanly via a normal cutoff multiplier.
\end{enumerate}

\subsection{Organization of the Paper}
The remainder of this paper is organized as follows. In Section~\ref{sec:prelim}, we recall the derivative-loss-free Neumann Strichartz estimates and local well-posedness theory from \cite{Meas2026Neumann}, and we establish the higher-regularity spatial bound $u \in L^5_{\mathrm{loc}}(I; W^{3/10, 5}_{\mathrm{loc}}(\overline{\Omega}))$ via finite speed of propagation localization, $L^p$ Neumann elliptic regularity, and complex interpolation. In Section~\ref{sec:morawetz}, we derive the truncated light-cone energy-flux decay, control the non-vanishing Neumann boundary traces via normal and tangential vector field multipliers, and prove a localized cylindrical Morawetz identity, culminating in potential energy $L^6$-nonconcentration at backward light-cone vertices. In Section~\ref{sec:bootstrap}, we combine $L^6$-nonconcentration with the fractional Sobolev bound in a localized Strichartz bootstrap argument to preclude finite-time blowup and complete the proof of Theorem~\ref{thm:main}. Finally, Section~\ref{sec:conclusion} summarizes our main findings and outlines open problems for future investigation.

\section{Preliminaries and Higher-Regularity Strichartz Estimates}\label{sec:prelim}

In this section, we recall the sharp local-in-time Strichartz estimates and local well-posedness results established in \cite{Meas2026Neumann} for the Neumann cylindrical wave model, and we prove an improved spatial regularity bound $u \in L^5_{\mathrm{loc}}(I; W^{3/10, 5}_{\mathrm{loc}}(\overline{\Omega}))$ via localized $L^p$ Neumann elliptic regularity and complex interpolation.

\subsection{Neumann Strichartz Estimates and Local Theory}\label{subsec:strichartz_local}

Let $\Delta_N$ denote the self-adjoint realization on $L^2(\Omega, d\mathbf{x})$ of the Friedlander cylindrical operator $\Delta = \pa_x^2 + (1+x)\pa_y^2 + \pa_z^2$ subject to homogeneous Neumann boundary conditions $\pa_\nu u|_{\pa\Omega} = 0$, defined via Friedrichs extension of the non-negative quadratic form $\int_\Omega |\nabla_g f|^2 \, d\mathbf{x}$ on $C_c^\infty(\overline{\Omega})$. Since $0$ lies at the bottom of the spectrum of $-\Delta_N$ on the unbounded half-space $\Omega = \{x > 0, \; (y,z) \in \R^2\}$, it is convenient to work with the strictly positive shifted operator
\[
P_N := 1 - \Delta_N,
\]
with domain $D(P_N) = \{ f \in H^2_{\mathrm{loc}}(\overline{\Omega}) \cap L^2(\Omega) : \pa_x^2 f, \, (1+x)\pa_y^2 f, \, \pa_z^2 f \in L^2(\Omega), \; \pa_\nu f|_{\pa\Omega} = 0 \}$. For $s \geq 0$, we define the inhomogeneous weighted Neumann Sobolev spaces $\mathcal{H}^s_N(\Omega) := D(P_N^{s/2})$ endowed with the norm $\norm{f}_{\mathcal{H}^s_N(\Omega)} := \norm{P_N^{s/2} f}_{L^2(\Omega)}$, and for $s < 0$ we set $\mathcal{H}^s_N(\Omega) := (\mathcal{H}^{-s}_N(\Omega))^*$. In particular, $\mathcal{H}^1_N(\Omega)$ coincides with the adapted energy space defined in Section 1.3 (satisfying $\mathcal{H}^1_N(\Omega) \hookrightarrow H^1(\Omega) \hookrightarrow L^6(\Omega)$ since $1 + x \geq 1$, so $E(u(0)) < +\infty$ for any $(u_0, u_1) \in \mathcal{H}^1_N(\Omega) \times L^2(\Omega)$), and for $0 \leq s < \frac{3}{2}$, functions in $\mathcal{H}^s_N(\Omega)$ belong to $H^s_{\mathrm{loc}}(\overline{\Omega})$ with norms equivalent to the standard $H^s(K)$ norms on every compact subset $K \Subset \overline{\Omega}$.

Consider the inhomogeneous linear Cauchy--Neumann problem on a bounded time interval $I = (t_0 - T, t_0 + T)$:
\begin{equation}\label{eq:lin_wave}
\begin{cases}
(\pa_t^2 - \Delta) v = F & \text{in } I \times \Omega, \\
\pa_\nu v\big|_{I \times \pa\Omega} = 0, \\
(v, \pa_t v)\big|_{t=t_0} = (v_0, v_1) \in \mathcal{H}^\beta_N(\Omega) \times \mathcal{H}^{\beta-1}_N(\Omega).
\end{cases}
\end{equation}
We say that a triple $(q, r, \beta)$ is \emph{cylindrically Strichartz admissible} if $2 \leq q \leq \infty$, $2 \leq r < \infty$, and
\begin{equation}\label{eq:admissible}
\frac{1}{q} \leq \frac{3}{4} \left( \frac{1}{2} - \frac{1}{r} \right), \qquad \beta = 3\left( \frac{1}{2} - \frac{1}{r} \right) - \frac{1}{q}.
\end{equation}
Notice that the energy-critical quintic exponent pair $(q, r, \beta) = (5, 10, 1)$ satisfies $\frac{1}{5} < \frac{3}{4}(\frac{1}{2} - \frac{1}{10}) = \frac{3}{10}$ and $\beta = 3(\frac{2}{5}) - \frac{1}{5} = 1$, so it lies strictly inside the admissible range \eqref{eq:admissible} without loss of derivatives.

\begin{theorem}[Sharp Neumann Strichartz Estimates \cite{Meas2026Neumann}]\label{thm:strichartz_neumann}
Let $(q, r, \beta)$ satisfy \eqref{eq:admissible}, and let $K \Subset \overline{\Omega}$ be a compact subset. Then for any $0 < T \leq 1$ and any solution $v$ to \eqref{eq:lin_wave} on $I = (t_0 - T, t_0 + T)$ supported in $K$ (or for the localized solution on $I \times K$), one has
\begin{equation}\label{eq:inhom_strichartz}
\norm{v}_{L^q(I; L^r(K))} + \norm{(v, \pa_t v)}_{C^0(I; \mathcal{H}^\beta_N(\Omega) \times \mathcal{H}^{\beta-1}_N(\Omega))} \lesssim_{T, K} \norm{v_0}_{\mathcal{H}^\beta_N(\Omega)} + \norm{v_1}_{\mathcal{H}^{\beta-1}_N(\Omega)} + \norm{F}_{L^1(I; \mathcal{H}^{\beta-1}_N(\Omega))}.
\end{equation}
In particular, for $(q, r, \beta) = (5, 10, 1)$,
\begin{equation}\label{eq:crit_strichartz}
\norm{v}_{L^5(I; L^{10}(K))} + \norm{(v, \pa_t v)}_{C^0(I; \mathcal{H}^1_N(\Omega) \times L^2(\Omega))} \lesssim_{T, K} \norm{(v_0, v_1)}_{\mathcal{H}^1_N(\Omega) \times L^2(\Omega)} + \norm{F}_{L^1(I; L^2(\Omega))}.
\end{equation}
\end{theorem}

\begin{remark}[Spatial Localization on Unbounded Cylindrical Domains]\label{rem:localization}
When $\Omega$ is the unbounded Friedlander half-space $\{x \geq 0, \; (y,z) \in \R^2\}$, the coefficient $(1+x)$ in \eqref{eq:friedlander_op} grows linearly as $x \to +\infty$. By finite speed of propagation for $(\pa_t^2 - \Delta)$, on any bounded time interval $I$ of length $|I| \leq 1$, data supported in a compact set $K_0 \Subset \overline{\Omega}$ remain supported in a slightly larger compact set $K_1 \Subset \overline{\Omega}$. Thus, localizing via smooth cutoff functions in space reduces all Strichartz and elliptic estimates to compact regions $K \Subset \overline{\Omega}$ where $\Delta$ is uniformly elliptic with bounded smooth coefficients.
\end{remark}

As a direct consequence of Theorem~\ref{thm:strichartz_neumann}, finite speed of propagation (Remark~\ref{rem:localization}), and a contraction mapping argument on the Duhamel formula, the following local well-posedness and blowup criterion hold.

\begin{theorem}[Local Well-Posedness and Blowup Criterion \cite{Meas2026Neumann}]\label{thm:LWP}
For every $(u_0, u_1) \in \mathcal{H}^1_N(\Omega) \times L^2(\Omega)$, there exists a maximal existence interval $(-T_-, T_+)$ with $T_-, T_+ > 0$ and a unique strong solution
\[
u \in C^0((-T_-, T_+); \mathcal{H}^1_N(\Omega)) \cap C^1((-T_-, T_+); L^2(\Omega)) \cap L^5_{\mathrm{loc}}((-T_-, T_+); L^{10}_{\mathrm{loc}}(\overline{\Omega}))
\]
to \eqref{eq:NLW} satisfying the energy identity $E(u(t)) = E(u(0))$ for all $t \in (-T_-, T_+)$, with a continuous data-to-solution map in the energy topology. Moreover:
\begin{enumerate}
    \item \textbf{Blowup criterion:} If $T_+ < +\infty$, then necessarily
    \begin{equation}\label{eq:blowup_criterion}
    \norm{u}_{L^5_{\mathrm{loc}}((0, T_+); L^{10}_{\mathrm{loc}}(\overline{\Omega}))} = +\infty
    \end{equation}
    (with the analogous statement if $T_- < +\infty$).
    \item \textbf{Small-data global well-posedness:} There exists $\varepsilon_0 > 0$ such that if $\norm{(u_0, u_1)}_{\mathcal{H}^1_N(\Omega) \times L^2(\Omega)} \leq \varepsilon_0$, then $T_- = T_+ = +\infty$ and $\norm{u}_{L^5(\mathbb{R}; L^{10}(K))} \lesssim_K \varepsilon_0$ for every compact subset $K \Subset \overline{\Omega}$.
\end{enumerate}
\end{theorem}

\subsection{$L^p$ Neumann Elliptic Regularity and Complex Interpolation}\label{subsec:elliptic_interp}

To upgrade the\\ $L^5_{\mathrm{loc}}(I; L^{10}_{\mathrm{loc}}(\overline{\Omega}))$ integrability of a local solution to fractional Sobolev regularity in space, we establish localized $L^p$ elliptic estimates and complex interpolation properties for the shifted Neumann operator $P_N = 1 - \Delta_N$.

For $1 < p < \infty$, the global $L^p$-realization $P_{N, p} = 1 - \Delta_{N, p}$ has domain
\[
D(P_{N, p}) := \big\{ f \in W^{2,p}_{\mathrm{loc}}(\overline{\Omega}) \cap L^p(\Omega) : \pa_x^2 f, \, (1+x)\pa_y^2 f, \, \pa_z^2 f \in L^p(\Omega), \; \pa_\nu f\big|_{\pa\Omega} = 0 \big\},
\]
while for any bounded open subset $U \subset \Omega^\circ := \{x > 0\} \times \R^2$ with smooth boundary $\pa U$, we write $W^{2,p}_N(U) := \{ f \in W^{2,p}(U) : \pa_\nu f|_{\pa U} = 0 \}$ and denote by $P_{N, U, p} := 1 - \Delta_{N, U, p}$ the shifted Neumann realization on $U$.

\begin{lemma}[Localized $L^p$ Neumann Elliptic Regularity]\label{lem:elliptic_Lp}
Let $1 < p < \infty$, and let $K \Subset K' \Subset \overline{\Omega}$ be nested compact subsets of $\overline{\Omega}$. For any $f \in W^{2,p}_{\mathrm{loc}}(\overline{\Omega})$ satisfying $\pa_\nu f|_{\pa\Omega} = 0$, we have
\begin{equation}\label{eq:elliptic_Lp}
\norm{f}_{W^{2,p}(K)} \lesssim_{p, K, K'} \norm{(1 - \Delta) f}_{L^p(K')} + \norm{f}_{L^p(K')}.
\end{equation}
Moreover, on any bounded open subset $\Omega_R \subset \Omega^\circ$ with $C^\infty$ boundary $\pa\Omega_R$ such that $K' \subset \overline{\Omega_R}$ and $\pa\Omega \cap K'$ lies in the relative interior of $\pa\Omega_R \cap \pa\Omega$, the operator $P_{N, \Omega_R, p} : W^{2,p}_N(\Omega_R) \to L^p(\Omega_R)$ is an isomorphism with bounded imaginary powers.
\end{lemma}

\begin{proof}
Let $\Omega_R \subset \Omega^\circ$ be a bounded open domain with $C^\infty$ boundary $\pa\Omega_R$ (constructed, for instance, by smoothly rounding off a cylindrical neighborhood of $K'$ tangentially into $\{x > 0\}$) such that $K' \subset \overline{\Omega_R}$ and $\pa\Omega \cap K'$ lies strictly in the relative interior of the flat portion $\pa\Omega_R \cap \pa\Omega$. On $\overline{\Omega_R}$, the operator $1 - \Delta$ is uniformly elliptic with smooth coefficients, and the Neumann boundary operator $\pa_\nu$ (where $\nu$ denotes the outward unit normal to $\pa\Omega_R$ with respect to the metric $g$, agreeing with $-\pa_x$ on $\pa\Omega_R \cap \pa\Omega$) satisfies the complementing (Lopatinskii--Shapiro) condition globally along the smooth boundary $\pa\Omega_R$, including across the smooth transition away from $\pa\Omega$.

For any smooth cutoff function $\eta \in C_c^\infty(\R^3)$ supported in $\overline{\Omega_R}$ near $\pa\Omega_R \cap \pa\Omega$ such that $\operatorname{supp}(\eta) \cap \pa\Omega_R$ lies strictly inside the relative interior of $\pa\Omega_R \cap \pa\Omega$ and $\pa_\nu \eta|_{\pa\Omega} = 0$ (which is achieved in coordinates $\mathbf{x} = (x, y, z)$ with $\pa\Omega = \{x=0\}$ by choosing $\eta(x,y,z) = \eta_1(x)\eta_2(y,z)$ with $\eta_1 \equiv 1$ near $x=0$), the product $\eta f$ satisfies $\pa_\nu(\eta f)|_{\pa\Omega_R} = 0$ and thus belongs to $W^{2,p}_N(\Omega_R)$. By the classical Agmon--Douglis--Nirenberg a priori estimates \cite{ADN1959}, we obtain
\begin{equation}\label{eq:ADN_cutoff}
\norm{\eta f}_{W^{2,p}(\Omega_R)} \lesssim_{p, \Omega_R} \norm{(1 - \Delta)(\eta f)}_{L^p(\Omega_R)} + \norm{\eta f}_{L^p(\Omega_R)}.
\end{equation}
Expanding $(1 - \Delta)(\eta f) = \eta (1 - \Delta)f - 2 \inner{\nabla_g \eta}{\nabla_g f}_G - (\Delta \eta) f$, we deduce for any compact sets $U \Subset V \Subset \overline{\Omega_R}$ (choosing $\eta \equiv 1$ on $U$ with $\operatorname{supp}(\eta) \cap \overline{\Omega} \subset V$) that
\begin{equation}\label{eq:nested_est}
\norm{f}_{W^{2,p}(U)} \lesssim_{p, U, V, \Omega_R} \norm{(1 - \Delta)f}_{L^p(V)} + \norm{f}_{W^{1,p}(V)}.
\end{equation}
To absorb the $\norm{\nabla f}_{L^p(V)}$ term, choose a bounded open subset $U_0 \subset \Omega^\circ$ with smooth boundary $\pa U_0$ such that $K \subset \overline{U_0}$ and $\overline{U_0}$ lies in the relative interior of $K'$ in $\overline{\Omega}$. Applying \eqref{eq:nested_est} with $(U, V) = (\overline{U_0}, K')$ together with the Gagliardo--Nirenberg interpolation inequality $\norm{f}_{W^{1,p}(U_0)} \leq \eps \norm{f}_{W^{2,p}(U_0)} + C_{\eps, U_0} \norm{f}_{L^p(U_0)}$ on the smooth domain $U_0$, we obtain
\[
\norm{f}_{W^{2,p}(U_0)} \lesssim_{p, U_0, K', \Omega_R} \norm{(1 - \Delta)f}_{L^p(K')} + \eps \norm{f}_{W^{2,p}(U_0)} + C_{\eps, U_0} \norm{f}_{L^p(U_0)}.
\]
Choosing $\eps > 0$ sufficiently small absorbs the $\eps \norm{f}_{W^{2,p}(U_0)}$ term into the left-hand side, and since $\norm{f}_{W^{2,p}(K)} \leq \norm{f}_{W^{2,p}(U_0)}$ and $\norm{f}_{L^p(U_0)} \leq \norm{f}_{L^p(K')}$, we obtain \eqref{eq:elliptic_Lp}.

Finally, since $\int_{\Omega_R} ((1-\Delta)v)\bar{v}\,d\mathbf{x} = \norm{v}_{L^2(\Omega_R)}^2 + \norm{\nabla_g v}_{L^2(\Omega_R)}^2 \geq \norm{v}_{L^2(\Omega_R)}^2$ for all $v \in W^{2,2}_N(\Omega_R)$, $P_{N,\Omega_R,2}$ is an isomorphism by the Lax--Milgram theorem. By elliptic regularity and standard $L^p$ Fredholm theory on the smooth bounded domain $\Omega_R$, $P_{N,\Omega_R,p} : W^{2,p}_N(\Omega_R) \to L^p(\Omega_R)$ is invertible for all $1 < p < \infty$, and the boundedness of its imaginary powers $P_{N,\Omega_R,p}^{i\tau}$ ($\tau \in \R$) on $L^p(\Omega_R)$ follows from Seeley \cite{Seeley1972}.
\end{proof}

We now identify the complex interpolation space between $L^5(\Omega_R)$ and $W^{2,5}_N(\Omega_R)$ at regularity index $s = \frac{3}{10}$. For $s \geq 0$ and $1 < p < \infty$, we denote by $W^{s,p}(\Omega_R) := \mathcal{H}^{s,p}(\Omega_R)$ the standard Bessel potential space on $\Omega_R$.

\begin{lemma}[Complex Interpolation for Neumann Spaces]\label{lem:interpolation}
Let $\Omega_R \subset \R^3$ be a bounded domain with smooth boundary. For $p = 5$ and $\theta = \frac{3}{20}$, the complex interpolation space satisfies
\begin{equation}\label{eq:complex_interp}
\big[ L^5(\Omega_R), \, W^{2,5}_N(\Omega_R) \big]_{3/20} = W^{3/10, 5}(\Omega_R),
\end{equation}
with equivalent norms, where $W^{3/10, 5}(\Omega_R)$ is the unrestricted Bessel potential space (carrying no boundary conditions).
\end{lemma}

\begin{proof}
By Seeley's theorem on complex interpolation with boundary conditions \cite{Seeley1972} (see also Triebel \cite[Theorem 4.3.3]{Triebel1978}), for a normal first-order boundary operator $\pa_\nu$ (of order $m_1 = 1$), the complex interpolation space $[L^p(\Omega_R), W^{2,p}_N(\Omega_R)]_\theta$ is given for $2\theta \neq 1 + \frac{1}{p}$ by
\[
W^{2\theta, p}_N(\Omega_R) = \begin{cases}
\big\{ f \in W^{2\theta, p}(\Omega_R) : \pa_\nu f|_{\pa\Omega_R} = 0 \big\} & \text{if } 2\theta > 1 + \frac{1}{p}, \\
W^{2\theta, p}(\Omega_R) & \text{if } 2\theta < 1 + \frac{1}{p}.
\end{cases}
\]
Setting $p = 5$ and $\theta = \frac{3}{20}$, we have $2\theta = \frac{3}{10} < \frac{6}{5} = 1 + \frac{1}{5}$. Hence the normal boundary trace $\pa_\nu f|_{\pa\Omega_R}$ is not defined on $W^{3/10, 5}(\Omega_R)$, and no boundary condition is imposed in the interpolated space, yielding \eqref{eq:complex_interp}.
\end{proof}

\subsection{Higher-Regularity Strichartz Estimate for Nonlinear Solutions}\label{subsec:higher_reg}

Combining Theorem~\ref{thm:strichartz_neumann}, Lemma~\ref{lem:elliptic_Lp}, and Lemma~\ref{lem:interpolation}, we deduce that any local energy-class solution possesses additional fractional spatial derivatives in $L^5_{\mathrm{loc}}(I; W^{3/10, 5}_{\mathrm{loc}}(\overline{\Omega}))$.

\begin{proposition}[Improved Spatial Regularity]\label{prop:higher_reg}
Let $I = [t_1, t_2]$ be a compact time interval with $|I| \leq 1$, and let $u$ be a strong solution to \eqref{eq:NLW} satisfying
\[
u \in C^0(I; \mathcal{H}_N^1(\Omega)) \cap C^1(I; L^2(\Omega)) \cap L^5_{\mathrm{loc}}\bigl(I; L^{10}_{\mathrm{loc}}(\overline{\Omega})\bigr).
\]
Then, for every compact subset $K \subset \overline{\Omega}$, we have
\begin{equation}\label{eq:W_3_10_5}
u \in L^5\bigl(I; W^{3/10, 5}(K)\bigr) \cap L^4\bigl(I; W^{1/4, 6}(K)\bigr),
\end{equation}
where $W^{s, p}(K)$ denotes the restriction of $W^{s, p}(\Omega)$ to $K$. Moreover, there exists a constant $C_{I,K,u} > 0$, depending only on $|I|$, $K$, $\Omega$, the energy norm $\sup_{t \in I} \|(u(t), \pa_t u(t))\|_{\mathcal{H}_N^1(\Omega) \times L^2(\Omega)}$, and the local spacetime norm $\|u\|_{L^5(I; L^{10}(K'))}$ for a sufficiently large compact neighborhood $K' \subset \overline{\Omega}$ of $K$, such that
\[
\|u\|_{L^5(I; W^{3/10, 5}(K))} + \|u\|_{L^4(I; W^{1/4, 6}(K))} \leq C_{I,K,u}.
\]
\end{proposition}

\begin{proof}
Fix a compact subset $K \Subset \overline{\Omega}$, and choose nested compact neighborhoods $K \Subset K' \Subset K'' \Subset \overline{\Omega}$ together with a bounded open domain $\Omega_R \subset \Omega^\circ$ with smooth boundary $\partial\Omega_R$ such that $K' \subset \Omega_R \cup (\partial\Omega_R \cap \partial\Omega)$, $\partial\Omega \cap K' \subset \partial\Omega_R$, and $\overline{\Omega_R} \subset K''$. Choose a smooth spatial cutoff $\eta \in C^\infty_c(\mathbb{R}^3)$ with $\eta \equiv 1$ on $K'$, $\operatorname{supp}(\eta) \cap \overline{\Omega} \subset K''$, and $\partial_\nu \eta|_{\partial\Omega} = 0$ (e.g., $\eta(x,y,z) = \eta_1(x)\eta_2(y,z)$ with $\eta_1 \equiv 1$ near $x = 0$). Since $u \in L^5_{\mathrm{loc}}(I; L^{10}_{\mathrm{loc}}(\overline{\Omega}))$ is a finite-energy weak solution, $\tilde{u} := \eta u$ satisfies the global Cauchy--Neumann problem on $I \times \Omega$ in the sense of distributions:
\begin{equation}\label{eq:local-wave-omega}
(\partial_t^2 - \Delta)\tilde{u} = -\eta u^5 - 2\langle \nabla_g \eta, \nabla_g u \rangle_G - (\Delta\eta)u \quad \text{in}\quad I \times \Omega, \quad \partial_\nu \tilde{u}\big|_{I \times \partial\Omega} = 0,
\end{equation}
with right-hand side in $L^1_{\mathrm{loc}}(I; L^2(\Omega))$.

Recall that $P_N = 1 - \Delta_N$ on $\Omega$. For any $\delta \in (0,1]$, the resolvent $J_\delta := (1 + \delta P_N)^{-1}$ commutes with $\partial_t^2 - \Delta_N$ on $\Omega$ and preserves the Neumann boundary condition $\partial_\nu(\cdot)|_{\partial\Omega} = 0$. Applying the smoothing operator $P_N^{3/20} J_\delta : \mathcal{H}^{-1}_N(\Omega) \to \mathcal{H}^{7/10}_N(\Omega)$ to \eqref{eq:local-wave-omega} shows that $v_\delta := P_N^{3/20} J_\delta \tilde{u}$ solves
\begin{equation}\label{eq:reg-wave-omega}
(\partial_t^2 - \Delta_N)v_\delta = -P_N^{3/20} J_\delta(\eta u^5) + \mathcal{R}_\delta \quad \text{in}\quad I \times \Omega, \quad \partial_\nu v_\delta\big|_{I \times \partial\Omega} = 0,
\end{equation}
where $\mathcal{R}_\delta := P_N^{3/20} J_\delta\bigl(-2\langle \nabla_g \eta, \nabla_g u \rangle_G - (\Delta\eta)u\bigr)$.

Observe that the triple $(q,r,\beta) = (5,5,\frac{7}{10})$ satisfies the cylindrical Strichartz admissibility condition \eqref{eq:admissible} since $\frac{1}{5} < \frac{3}{4}(\frac{1}{2}-\frac{1}{5}) = \frac{9}{40}$ and $3(\frac{1}{2}-\frac{1}{5}) - \frac{1}{5} = \frac{7}{10}$. Applying the inhomogeneous Neumann Strichartz estimate \eqref{eq:inhom_strichartz} on $\Omega$ over any subinterval $I_j = [\tau_j, \tau_{j+1}] \subseteq I$ yields
\begin{align}\label{eq:strichartz-frac-omega}
\bigl\| P_N^{3/20} J_\delta \tilde{u} \bigr\|_{L^5(I_j; L^5(K'))} &\lesssim_{K'} \bigl\| P_N^{3/20} J_\delta \tilde{u}(\tau_j) \bigr\|_{\mathcal{H}^{7/10}_N(\Omega)} + \bigl\| P_N^{3/20} J_\delta \partial_t \tilde{u}(\tau_j) \bigr\|_{\mathcal{H}^{-3/10}_N(\Omega)} \nonumber\\
&\quad + \bigl\| P_N^{3/20} J_\delta(\eta u^5) \bigr\|_{L^1(I_j; \mathcal{H}^{-3/10}_N(\Omega))} + \|\mathcal{R}_\delta\|_{L^1(I_j; \mathcal{H}^{-3/10}_N(\Omega))}.
\end{align}
We bound each term on the right-hand side of \eqref{eq:strichartz-frac-omega} uniformly in $\delta \in (0,1]$:
\begin{enumerate}
\item \emph{Initial data and cutoff remainder terms:} Since $\|J_\delta\|_{\mathcal{L}(L^2(\Omega))} \le 1$ uniformly in $\delta > 0$ and $P_N^{3/20}$ maps $\mathcal{H}^1_N(\Omega) \to \mathcal{H}^{7/10}_N(\Omega)$ and $L^2(\Omega) \to \mathcal{H}^{-3/10}_N(\Omega)$ isometrically, H\"older's inequality on $K''$ ($\|u(\tau_j)\|_{L^2(K'')} \lesssim_{K''} \|u(\tau_j)\|_{L^6(K'')} \lesssim E(u(0))^{1/6}$) and energy conservation yield
\[
\bigl\| P_N^{3/20} J_\delta \tilde{u}(\tau_j) \bigr\|_{\mathcal{H}^{7/10}_N(\Omega)} + \bigl\| P_N^{3/20} J_\delta \partial_t \tilde{u}(\tau_j) \bigr\|_{\mathcal{H}^{-3/10}_N(\Omega)} \le \|\tilde{u}(\tau_j)\|_{\mathcal{H}^1_N(\Omega)} + \|\partial_t \tilde{u}(\tau_j)\|_{L^2(\Omega)} \lesssim_{K'', E(u(0))} 1.
\]
Similarly, since $-2\langle \nabla_g \eta, \nabla_g u \rangle_G - (\Delta\eta)u \in C^0(I; L^2(\Omega))$, the cutoff remainder satisfies
\[
\|\mathcal{R}_\delta\|_{L^1(I_j; \mathcal{H}^{-3/10}_N(\Omega))} \le \bigl\| -2\langle \nabla_g \eta, \nabla_g u \rangle_G - (\Delta\eta)u \bigr\|_{L^1(I_j; L^2(\Omega))} \lesssim_{K'', E(u(0))} |I_j|.
\]

\item \emph{Nonlinear forcing term:}
By the definition of the negative Sobolev norm and the spectral calculus for $P_N=1-\Delta_N$, we have
\[
\bigl\|P_N^{3/20}J_\delta(\eta u^5)\bigr\|_{\mathcal H_N^{-3/10}(\Omega)}
= \bigl\|P_N^{-3/20}P_N^{3/20}J_\delta(\eta u^5)\bigr\|_{L^2(\Omega)}
= \bigl\|J_\delta(\eta u^5)\bigr\|_{L^2(\Omega)}
\leq \|\eta u^5\|_{L^2(\Omega)},
\]
where we used the $L^2(\Omega)$-contractivity of $J_\delta=(1+\delta P_N)^{-1}$. Consequently, since $\operatorname{supp}(\eta)\cap\overline{\Omega}\subset K''$, H\"older's inequality in space and time yields
\[
\bigl\|P_N^{3/20}J_\delta(\eta u^5)\bigr\|_{L^1(I_j;\mathcal H_N^{-3/10}(\Omega))}
\leq \|\eta u^5\|_{L^1(I_j;L^2(\Omega))}
\lesssim_\eta \|u\|_{L^5(I_j;L^{10}(K''))}^5,
\]
uniformly in $\delta\in(0,1]$.
\end{enumerate}
To pass from \eqref{eq:strichartz-frac-omega} to $W^{3/10,5}(K)$, choose smooth cutoffs $\chi, \tilde{\chi}, \hat{\chi} \in C^\infty_c(\mathbb{R}^3)$ such that $\chi \equiv 1$ on $K$, $\operatorname{supp}(\chi) \cap \overline{\Omega} \subset \{\tilde{\chi} = 1\}$, $\operatorname{supp}(\tilde{\chi}) \cap \overline{\Omega} \subset \{\hat{\chi} = 1\}$, $\operatorname{supp}(\hat{\chi}) \cap \overline{\Omega} \subset K'$, $\partial_\nu \chi|_{\partial\Omega} = \partial_\nu \tilde{\chi}|_{\partial\Omega} = \partial_\nu \hat{\chi}|_{\partial\Omega} = 0$, and $\chi, \tilde{\chi}, \hat{\chi}$ all vanish in a neighborhood of $\partial\Omega_R \setminus \partial\Omega$. On $\Omega_R$, let $P_{N,R} := 1 - \Delta_{N,\Omega_R}$ be the shifted Neumann operator on $\Omega_R$. Because $1 - \Delta_{N,\Omega_R,p} : W^{2,p}_N(\Omega_R) \to L^p(\Omega_R)$ is an isomorphism for $p \in \{5,6\}$ (Lemma~\ref{lem:elliptic_Lp}) and $P_{N,R,2} \ge 1$ is self-adjoint on $L^2(\Omega_R)$, standard elliptic resolvent estimates on the smooth bounded domain $\Omega_R$ give, for all $\lambda \ge 0$ and $p \in \{5,6\}$,
\begin{equation}\label{eq:res_bounds}
\|(\lambda + P_{N,R})^{-1}\|_{\mathcal{L}(L^p(\Omega_R))} \lesssim_{\Omega_R} (1 + \lambda)^{-1}, \qquad
\|\nabla (\lambda + P_{N,R})^{-1}\|_{\mathcal{L}(L^p(\Omega_R))} \lesssim_{\Omega_R} (1 + \lambda)^{-1/2},
\end{equation}
where the gradient bound follows by interpolating $\|(\lambda + P_{N,R})^{-1}g\|_{W^{2,p}(\Omega_R)} \lesssim \|g\|_{L^p(\Omega_R)}$ with the $L^p \to L^p$ bound.

Fix $\delta \in (0,1]$, $t \in I$, and $\alpha \in (0, \frac{1}{2})$, and set $f := J_\delta \tilde{u}(t) \in D(P_N) \subset H^2_{\mathrm{loc}}(\overline{\Omega}) \hookrightarrow L^6(K')$. Since $\partial_\nu(\chi f)|_{\partial\Omega_R} = 0$ and $\operatorname{supp}(\chi) \cap \overline{\Omega} \subset K'$, we have $\chi f \in W^{2,p}_N(\Omega_R)$ for $p \in \{5,6\}$, and on $\Omega_R$ the differential identity
\begin{equation}\label{eq:diff_comm_local}
P_{N,R}(\chi f) = (1 - \Delta)(\chi f) = \chi P_N f + R_\chi f, \qquad R_\chi f := -2\langle \nabla_g \chi, \nabla_g f \rangle_G - (\Delta \chi)f,
\end{equation}
holds pointwise, with analogous identities for $\tilde{\chi}$ and $\hat{\chi}$. By Balakrishnan's fractional power formula for sectorial operators,
\begin{equation}\label{eq:balakrishnan_local}
P_{N,R}^{\alpha}(\chi f) = \frac{\sin(\pi \alpha)}{\pi} \int_0^\infty \lambda^{\alpha - 1} (\lambda + P_{N,R})^{-1} P_{N,R}(\chi f) \, d\lambda.
\end{equation}
Note first that for any $\lambda \ge 0$, $v_\lambda := (\lambda + P_N)^{-1} f \in D(P_N)$ satisfies $\|v_\lambda\|_{L^2(\Omega)} \le (1+\lambda)^{-1}\|f\|_{L^2(\Omega)}$ and $(\lambda + P_{N,R})(\tilde{\chi} v_\lambda) = \tilde{\chi} f + R_{\tilde{\chi}}(\hat{\chi} v_\lambda)$ on $\Omega_R$ with $\partial_\nu(\tilde{\chi} v_\lambda)|_{\partial\Omega_R} = 0$, so
\[
\tilde{\chi} v_\lambda = (\lambda + P_{N,R})^{-1}(\tilde{\chi} f) + (\lambda + P_{N,R})^{-1}\bigl(R_{\tilde{\chi}}(\hat{\chi} v_\lambda)\bigr).
\]
Writing $R_{\tilde{\chi}}(\hat{\chi} v_\lambda) = -\operatorname{div}(2\hat{\chi} v_\lambda G\nabla\tilde{\chi}) + (\Delta\tilde{\chi})\hat{\chi} v_\lambda$ (with $(G\nabla\tilde{\chi})\cdot\nu = 0$ on $\partial\Omega_R$), duality with the $L^2(\Omega_R)$ gradient resolvent bound and the 3D Sobolev embedding $H^1(\Omega_R) \hookrightarrow L^6(\Omega_R) \hookrightarrow L^p(\Omega_R)$ ($p \in \{5,6\}$) give $\|(\lambda + P_{N,R})^{-1}(R_{\tilde{\chi}}(\hat{\chi} v_\lambda))\|_{L^p(\Omega_R)} \lesssim_{\Omega_R, K'} \|\hat{\chi} v_\lambda\|_{L^2(\Omega_R)} \le (1+\lambda)^{-1}\|f\|_{L^2(\Omega)}$. Combining this with \eqref{eq:res_bounds} yields, for all $\lambda \ge 0$ and $p \in \{5,6\}$,
\begin{equation}\label{eq:local_res_v}
\|\tilde{\chi} (\lambda + P_N)^{-1} f\|_{L^p(\Omega_R)} \lesssim_{\Omega_R, K'} (1 + \lambda)^{-1} \bigl(\|f\|_{L^p(K')} + \|f\|_{L^2(\Omega)}\bigr).
\end{equation}

We now split \eqref{eq:balakrishnan_local} into $\lambda \in (0,1)$ and $\lambda \in [1, \infty)$:
\begin{enumerate}
\item For $\lambda \in (0,1)$, writing $(\lambda + P_{N,R})^{-1} P_{N,R}(\chi f) = \chi f - \lambda (\lambda + P_{N,R})^{-1}(\chi f)$ and applying \eqref{eq:res_bounds} yields
\[
\left\| \int_0^1 \lambda^{\alpha - 1} (\lambda + P_{N,R})^{-1} P_{N,R}(\chi f) \, d\lambda \right\|_{L^p(\Omega_R)} \lesssim_{\Omega_R, \alpha} \|\chi f\|_{L^p(\Omega_R)} \lesssim \|f\|_{L^p(K')}.
\]
\item For $\lambda \in [1, \infty)$, substituting \eqref{eq:diff_comm_local} gives $(\lambda + P_{N,R})^{-1} P_{N,R}(\chi f) = (\lambda + P_{N,R})^{-1}(\chi P_N f) + (\lambda + P_{N,R})^{-1}(R_\chi f)$. Writing $R_\chi f = -\operatorname{div}(2f G\nabla\chi) + (\Delta\chi)f$ and using the dual of the gradient resolvent estimate in \eqref{eq:res_bounds} on $L^{p'}(\Omega_R)$ gives
\[
\|(\lambda + P_{N,R})^{-1}(R_\chi f)\|_{L^p(\Omega_R)} \lesssim_{\Omega_R, \chi} (1 + \lambda)^{-1/2} \|f\|_{L^p(K')},
\]
which is integrable against $\lambda^{\alpha - 1}$ on $[1, \infty)$ as $\alpha < \frac{1}{2}$. Next, for $w_\lambda := (\lambda + P_N)^{-1}(P_N f) = f - \lambda v_\lambda \in D(P_N)$, observe that on $\operatorname{supp}(\chi) \subset \{\tilde{\chi} = 1\}$ we have $\chi w_\lambda = \chi(\tilde{\chi} w_\lambda)$ and $(\lambda + P_{N,R})(\tilde{\chi} w_\lambda) = \tilde{\chi} P_N f + R_{\tilde{\chi}} w_\lambda$ on $\Omega_R$ with $\partial_\nu(\tilde{\chi} w_\lambda)|_{\partial\Omega_R} = 0$. Hence
\[
(\lambda + P_{N,R})^{-1}(\chi P_N f) = \chi (\lambda + P_N)^{-1} P_N f - (\lambda + P_{N,R})^{-1}\bigl(R_\chi(\tilde{\chi} w_\lambda)\bigr).
\]
Since $\tilde{\chi} w_\lambda = \tilde{\chi} f - \lambda \tilde{\chi} v_\lambda$, \eqref{eq:local_res_v} implies $\|\tilde{\chi} w_\lambda\|_{L^p(\Omega_R)} \lesssim_{\Omega_R, K'} \|f\|_{L^p(K')} + \|f\|_{L^2(\Omega)}$ for $\lambda \ge 1$, and thus
\[
\bigl\|(\lambda + P_{N,R})^{-1}\bigl(R_\chi(\tilde{\chi} w_\lambda)\bigr)\bigr\|_{L^p(\Omega_R)} \lesssim_{\Omega_R, K'} (1 + \lambda)^{-1/2} \bigl(\|f\|_{L^p(K')} + \|f\|_{L^2(\Omega)}\bigr).
\]
Reassembling the leading term via Balakrishnan's formula on $\Omega$,
\[
\frac{\sin(\pi\alpha)}{\pi}\int_1^\infty \lambda^{\alpha - 1} \chi (\lambda + P_N)^{-1} P_N f \, d\lambda = \chi P_N^\alpha f - \frac{\sin(\pi\alpha)}{\pi} \int_0^1 \lambda^{\alpha - 1} \chi\bigl(f - \lambda v_\lambda\bigr)\, d\lambda,
\]
and bounding $\|\chi v_\lambda\|_{L^p(\Omega_R)} \lesssim \|\tilde{\chi} v_\lambda\|_{L^p(\Omega_R)}$ for $\lambda \in (0,1)$ via \eqref{eq:local_res_v}, we obtain
\begin{equation}\label{eq:comm-bound-alpha}
\bigl\| P_{N,R}^{\alpha}(\chi J_\delta \tilde{u})(t) \bigr\|_{L^p(\Omega_R)} \lesssim_{\Omega_R, K', \alpha} \bigl\| P_N^{\alpha} J_\delta \tilde{u}(t) \bigr\|_{L^p(K')} + \|J_\delta \tilde{u}(t)\|_{L^p(K')} + \|J_\delta \tilde{u}(t)\|_{L^2(\Omega)}.
\end{equation}
\end{enumerate}

Specializing \eqref{eq:comm-bound-alpha} to $(p, \alpha) = (5, \frac{3}{20})$, noting that $\chi J_\delta \tilde{u}(t) \in W^{2,5}_N(\Omega_R) \subset D(P_{N,R,5}^{3/20})$, and applying Lemma~\ref{lem:elliptic_Lp}, Lemma~\ref{lem:interpolation}, and Seeley's bounded imaginary powers theorem~\cite{Seeley1972} identifying $D(P_{N,R,5}^{3/20}) = [L^5(\Omega_R), W^{2,5}_N(\Omega_R)]_{3/20} = W^{3/10,5}(\Omega_R)$, we obtain
\begin{align}\label{eq:interp-bound}
\|\chi J_\delta \tilde{u}\|_{L^5(I; W^{3/10,5}(K))} &\le \|\chi J_\delta \tilde{u}\|_{L^5(I; W^{3/10,5}(\Omega_R))}\nonumber\\& \lesssim_{\Omega_R, K'} \bigl\| P_N^{3/20} J_\delta \tilde{u} \bigr\|_{L^5(I; L^5(K'))} + \|J_\delta \tilde{u}\|_{L^5(I; L^5(K'))} + \|J_\delta \tilde{u}\|_{L^5(I; L^2(\Omega))}.
\end{align}
Since $\operatorname{supp}(\tilde{u}(t)) \subset K''$ and $K''$ is bounded, H\"older's inequality and \eqref{eq:local_res_v} at $\lambda = \delta^{-1} \ge 1$ yield
\[
\|J_\delta \tilde{u}\|_{L^5(I; L^5(K'))} + \|J_\delta \tilde{u}\|_{L^5(I; L^2(\Omega))} \lesssim_{\Omega_R, K', K''} \|\tilde{u}\|_{L^5(I; L^5(K''))} + \|\tilde{u}\|_{L^5(I; L^2(\Omega))} \lesssim_{K''} \|u\|_{L^5(I; L^{10}(K''))}.
\]
Combining \eqref{eq:strichartz-frac-omega} on $I_j = I$ with \eqref{eq:interp-bound}, we conclude that
\[
\sup_{\delta \in (0,1]} \|\chi J_\delta \tilde{u}\|_{L^5(I; W^{3/10,5}(K))} \le C_{I, K, u} < +\infty.
\]
Since $\chi J_\delta \tilde{u} \to \chi \tilde{u} = u$ on $K$ in $L^5(I; L^5(K))$ as $\delta \to 0^+$ and $L^5(I; W^{3/10,5}(K))$ is reflexive, passing to a weakly convergent subsequence yields $u \in L^5(I; W^{3/10,5}(K))$ with $\|u\|_{L^5(I; W^{3/10,5}(K))} \le C_{I,K,u}$.
\end{proof}

\section{Light-Cone Energy Flux, Boundary Trace Estimates, and Morawetz Identity}\label{sec:morawetz}

In this section, we establish the nonconcentration of the potential energy $\int |u|^6 \, d\mathbf{x}$ at the vertex of any backward light cone in the Friedlander cylindrical model
\[
\Omega = \big\{ \mathbf{x} = (x, y, z) \in \R^3 : x \geq 0, \; (y, z) \in \R^2 \big\}, \quad \pa\Omega = \{x = 0\},
\]
equipped with the Friedlander cylindrical operator
\begin{equation}\label{eq:cyl_op_sec3}
\Delta = \pa_x^2 + (1+x)\pa_y^2 + \pa_z^2
\end{equation}
and flat Lebesgue volume element $d\mathbf{x} = dx \, dy \, dz$. Let $G := \operatorname{diag}(1, \, 1+x, \, 1)$ denote the principal symbol matrix of $\Delta$, so that $\Delta u = \operatorname{div}(G \nabla u)$, where $\operatorname{div}$ and $\nabla$ denote the standard Euclidean divergence and gradient on $\R^3$. Throughout this section, we write
\begin{align*}
\inner{\nabla u}{\nabla v}_G &:= \pa_x u \, \pa_x v + (1+x)\pa_y u \, \pa_y v + \pa_z u \, \pa_z v, \\
 |\nabla_g u|^2 &:= \inner{\nabla u}{\nabla u}_G = |\pa_x u|^2 + (1+x)|\pa_y u|^2 + |\pa_z u|^2,
\end{align*}
and $\nu = -\pa_x$ for the outward unit normal to $\pa\Omega = \{x=0\}$ (so that $\pa_\nu u = -\pa_x u = 0$ on $\pa\Omega$). Note that $d_g(\mathbf{x}, \mathbf{x}_0)$ denotes the Riemannian optical distance induced by the dual metric $g = dx^2 + (1+x)^{-1}dy^2 + dz^2$, which satisfies the eikonal equation $|\nabla_g d_g(\cdot, \mathbf{x}_0)|^2 = |\pa_x d_g|^2 + (1+x)|\pa_y d_g|^2 + |\pa_z d_g|^2 = 1$ almost everywhere.

\subsection{Backward Light Cones and Energy-Flux Decay}\label{subsec:flux}

Suppose by contradiction that the maximal forward existence time $T_+$ in Theorem~\ref{thm:LWP} is finite. By time-translation invariance, we may shift time so that $T_+ = 0$, meaning that $u$ is a strong solution on $(-T, 0) \times \Omega$ for some $T > 0$ and $\norm{u}_{L^5_{\mathrm{loc}}((-T, 0); L^{10}_{\mathrm{loc}}(\overline{\Omega}))} = +\infty$.

Fix a vertex $(0, \mathbf{x}_0) \in \{0\} \times \overline{\Omega}$, where $\mathbf{x}_0 = (x_0, y_0, z_0)$ with $x_0 \geq 0$. For $-T < t_1 < t_2 < 0$, we define the backward light cone, its time slices, its lateral mantle, and its truncated frustum by
\begin{align*}
C &:= \big\{ (t, \mathbf{x}) \in (-T, 0) \times \Omega : d_g(\mathbf{x}, \mathbf{x}_0) < -t \big\}, \\
D(t) &:= \big\{ \mathbf{x} \in \Omega : d_g(\mathbf{x}, \mathbf{x}_0) < -t \big\}, \\
M_{t_1}^{t_2} &:= \big\{ (t, \mathbf{x}) \in [t_1, t_2] \times \Omega : d_g(\mathbf{x}, \mathbf{x}_0) = -t \big\}, \\
C_{t_1}^{t_2} &:= \big\{ (t, \mathbf{x}) \in [t_1, t_2] \times \Omega : d_g(\mathbf{x}, \mathbf{x}_0) < -t \big\}.
\end{align*}
Since $|\nabla_g d_g(\cdot, \mathbf{x}_0)|^2 = 1$ almost everywhere, the outward unit Euclidean space-time normal to the lateral mantle $M_{t_1}^{t_2}$ is $(1 + |\nabla d_g|^2)^{-1/2} (1, \nabla d_g)$. Defining the local energy density and flux integral by
\begin{align*}
e(u) &:= \frac{1}{2} |\pa_t u|^2 + \frac{1}{2} |\nabla_g u|^2 + \frac{1}{6} |u|^6, \\
\operatorname{Flux}(t_1, t_2) &:= \int_{M_{t_1}^{t_2}} \left( \frac{1}{2} \big| \pa_t u + \inner{\nabla u}{\nabla d_g}_G \big|^2 + \frac{1}{2} |\nabla_{\mathrm{ang}} u|^2 + \frac{1}{6} |u|^6 \right) \frac{d\sigma_M}{\sqrt{1 + |\nabla d_g|^2}},
\end{align*}
where $|\nabla_{\mathrm{ang}} u|^2 := |\nabla_g u|^2 - |\inner{\nabla u}{\nabla d_g}_G|^2 \geq 0$ by the Cauchy--Schwarz inequality for $\inner{\cdot}{\cdot}_G$ (as $|\nabla_g d_g|^2 = 1$) and $d\sigma_M$ denotes the Euclidean surface measure on $M_{t_1}^{t_2}$, we obtain the following monotonicity and flux decay lemma.

\begin{lemma}[Light-Cone Energy-Flux Identity and Decay]\label{lem:flux}
For any $-T < t_1 < t_2 < 0$, the solution $u$ to \eqref{eq:NLW} satisfies
\begin{equation}\label{eq:flux_id}
\int_{D(t_2)} e(u(t_2)) \, d\mathbf{x} - \int_{D(t_1)} e(u(t_1)) \, d\mathbf{x} = - \operatorname{Flux}(t_1, t_2).
\end{equation}
In particular, $\int_{D(t)} e(u(t)) \, d\mathbf{x}$ is non-increasing as $t \to 0^-$, and
\begin{equation}\label{eq:flux_decay}
\lim_{t_1 \to 0^-} \operatorname{Flux}(t_1, 0) = 0.
\end{equation}
\end{lemma}

\begin{proof}
By standard approximation with smooth solutions (using persistence of regularity and local well-posedness), we multiply $(\pa_t^2 - \Delta)u + u^5 = 0$ by $\pa_t u$ and integrate over $C_{t_1}^{t_2}$ with respect to $dt \, d\mathbf{x}$. Using $\Delta u = \operatorname{div}(G \nabla u)$ and the symmetry of $G$, we obtain the exact divergence identity
\[
\pa_t e(u) - \operatorname{div} (\pa_t u \, G \nabla u) = 0 \quad \text{in } C_{t_1}^{t_2}.
\]
Applying the Euclidean divergence theorem over $C_{t_1}^{t_2}$, the boundary consists of $D(t_2) \times \{t_2\}$, $D(t_1) \times \{t_1\}$, the lateral mantle $M_{t_1}^{t_2}$, and the physical boundary piece $([t_1, t_2] \times \pa\Omega) \cap C_{t_1}^{t_2}$. On $\pa\Omega = \{x=0\}$, we have $(G \nabla u) \cdot \nu = -\pa_x u = \pa_\nu u = 0$, so the boundary flux integrand $-\pa_t u (G \nabla u) \cdot \nu$ vanishes identically. On $M_{t_1}^{t_2}$, the outward space-time normal contribution is $(1 + |\nabla d_g|^2)^{-1/2} \big( e(u) + \pa_t u \inner{\nabla u}{\nabla d_g}_G \big)$, and completing the square using $|\nabla_g u|^2 = |\inner{\nabla u}{\nabla d_g}_G|^2 + |\nabla_{\mathrm{ang}} u|^2$ gives
\[
e(u) + \pa_t u \inner{\nabla u}{\nabla d_g}_G = \frac{1}{2} \big| \pa_t u + \inner{\nabla u}{\nabla d_g}_G \big|^2 + \frac{1}{2} |\nabla_{\mathrm{ang}} u|^2 + \frac{1}{6} |u|^6.
\]
This yields \eqref{eq:flux_id}. Since $\operatorname{Flux}(t_1, t_2) \geq 0$ and $0 \leq \int_{D(t)} e(u(t)) \, d\mathbf{x} \leq E(u(0)) < +\infty$, the limit $\lim_{t \to 0^-} \int_{D(t)} e(u(t)) \, d\mathbf{x}$ exists and is finite, which immediately implies \eqref{eq:flux_decay}.
\end{proof}

\subsection{Neumann Boundary Trace Control}\label{subsec:boundary_trace}

In contrast to the Dirichlet case where $u|_{\pa\Omega} = 0$, under Neumann boundary conditions the boundary trace $u|_{\pa\Omega}$ does not vanish. Following Burq and Planchon \cite{BP2009}, we control the space-time boundary integral of $|\pa_t u|^2 - |\nabla_{\mathrm{tan}} u|^2 - \frac{1}{3}|u|^6$ on $\pa\Omega = \{x=0\}$ by testing \eqref{eq:NLW} against a normal vector field multiplier.

Crucially, on the boundary $\pa\Omega = \{x=0\}$, the cylindrical coefficient satisfies $1 + x = 1$, so the induced quadratic form on $\pa\Omega$ is the flat Euclidean gradient squared
\[
|\nabla_{\mathrm{tan}} u|^2\big|_{x=0} = |\pa_y u|^2 + |\pa_z u|^2,
\]
with surface area element $dy \, dz$.

\begin{lemma}[Neumann Boundary Trace Identity]\label{lem:boundary_trace}
Let $\chi \in C_c^\infty([0, 1))$ be a smooth cutoff function with $\chi(0) = 1$ and $\chi'(0) = 0$, and define the vector field $Z := \chi(x) \pa_x$. Then for any $-T < t_1 < t_2 < 0$, we have
\begin{equation}\label{eq:boundary_trace}
\frac{1}{2} \int_{t_1}^{t_2} \int_{\pa\Omega \cap D(t)} \left( |\pa_t u|^2 - |\pa_y u|^2 - |\pa_z u|^2 - \frac{1}{3} |u|^6 \right) dy \, dz \, dt = \mathcal{O}\big(E(u(0))\big),
\end{equation}
uniformly for $-1 \leq t_1 < t_2 < 0$. Consequently, for any $-1 \leq t_1 < 0$, the time-weighted boundary trace satisfies
\begin{equation}\label{eq:boundary_trace_weighted}
\int_{t_1}^{0} \int_{\pa\Omega \cap D(t)} (-t) \left( |\pa_t u|^2 - |\pa_y u|^2 - |\pa_z u|^2 - \frac{1}{3} |u|^6 \right) dy \, dz \, dt = \mathcal{O}\big(|t_1| \, E(u(0))\big).
\end{equation}
\end{lemma}

\begin{proof}
We multiply $(\pa_t^2 - \Delta)u + u^5 = 0$ by $Z u = \chi(x) \pa_x u$ and integrate over $C_{t_1}^{t_2}$ with respect to $dt \, d\mathbf{x}$. Note first that in Lebesgue measure, $\operatorname{div} Z = \pa_x \chi(x) = \chi'(x)$, and on $\pa\Omega = \{x=0\}$ the outward unit normal is $\nu = -\pa_x$, so $Z \cdot \nu = -\chi(0) = -1$. Integrating by parts in time and space yields
\begin{align*}
\int_{C_{t_1}^{t_2}} (\pa_t^2 u) (Z u) \, dt \, d\mathbf{x}
&= \left[ \int_{D(t)} \pa_t u \, Z u \, d\mathbf{x} \right]_{t_1}^{t_2} - \frac{1}{2} \int_{C_{t_1}^{t_2}} Z(|\pa_t u|^2) \, dt \, d\mathbf{x} + \text{Flux terms on } M_{t_1}^{t_2} \\
&= \frac{1}{2} \int_{t_1}^{t_2} \int_{\pa\Omega \cap D(t)} \chi(0) |\pa_t u|^2 \, dy \, dz \, dt + \frac{1}{2} \int_{C_{t_1}^{t_2}} \chi'(x) |\pa_t u|^2 \, dt \, d\mathbf{x} + \mathcal{O}\big(E(u(0))\big),
\end{align*}
where the slice integrals at $t_1, t_2$ and the mantle flux on $M_{t_1}^{t_2}$ are bounded by $C E(u(0))$ via Lemma~\ref{lem:flux}.

Similarly, for the spatial elliptic term $\Delta u = \operatorname{div}(G \nabla u)$, integrating by parts with respect to $d\mathbf{x}$ gives
\[
- \int_{C_{t_1}^{t_2}} (\Delta u) (Z u) \, dt \, d\mathbf{x}
= \int_{C_{t_1}^{t_2}} \inner{\nabla u}{\nabla (Z u)}_G \, dt \, d\mathbf{x} - \int_{\pa C_{t_1}^{t_2}} (G \nabla u \cdot \nu_{\mathrm{ext}})(Z u) \, d\sigma.
\]
On $\pa\Omega = \{x=0\}$, $G \nabla u \cdot \nu = -\pa_x u = \pa_\nu u = 0$, so the boundary integral on $\pa\Omega$ vanishes identically. Meanwhile, in the interior $C_{t_1}^{t_2}$, expanding $\inner{\nabla u}{\nabla(\chi(x)\pa_x u)}_G$ explicitly gives
\begin{align*}
\inner{\nabla u}{\nabla(\chi \pa_x u)}_G
&= \chi'(x) |\pa_x u|^2 + \frac{1}{2} \chi(x) \pa_x \big( |\pa_x u|^2 + (1+x)|\pa_y u|^2 + |\pa_z u|^2 \big) - \frac{1}{2} \chi(x) |\pa_y u|^2 \\
&= \frac{1}{2} Z\big(|\nabla_g u|^2\big) + \chi'(x) |\pa_x u|^2 - \frac{1}{2} \chi(x) |\pa_y u|^2.
\end{align*}
Integrating $\frac{1}{2} Z(|\nabla_g u|^2)$ by parts over $C_{t_1}^{t_2}$ produces the boundary term on $\partial\Omega = \{x=0\}$ (where $Z \cdot \nu = -1$ and $1+x = 1$):
\[
- \frac{1}{2} \int_{t_1}^{t_2} \int_{\partial\Omega \cap D(t)} \big( |\partial_y u|^2 + |\partial_z u|^2 \big) \, dy \, dz \, dt,
\]
since $\partial_x u|_{x=0} = 0$, while all bulk commutator terms are bounded by $C \int_{t_1}^{t_2} E(u(t)) \, dt \le C E(u(0))$ (as $|t_2 - t_1| \le 1$) and the mantle boundary term on $M_{t_1}^{t_2}$ is bounded by $C E(u(0))$ via $|\partial_x d_g| \le |\nabla_g d_g| = 1$ and energy conservation.

Finally, for the nonlinear term $u^5 Z u = \frac{1}{6} Z(|u|^6)$, integration by parts gives
\[
\int_{C_{t_1}^{t_2}} u^5 Z u \, dt \, d\mathbf{x} = - \frac{1}{6} \int_{t_1}^{t_2} \int_{\pa\Omega \cap D(t)} |u|^6 \, dy \, dz \, dt - \frac{1}{6} \int_{C_{t_1}^{t_2}} \chi'(x) |u|^6 \, dt \, d\mathbf{x} + \mathcal{O}\big(E(u(0))\big).
\]
Combining the three identities establishes \eqref{eq:boundary_trace}. To deduce \eqref{eq:boundary_trace_weighted}, set
\[
\Phi(s) := \int_{s}^{0} \int_{\pa\Omega \cap D(t)} \left( |\pa_t u|^2 - |\pa_y u|^2 - |\pa_z u|^2 - \frac{1}{3} |u|^6 \right) dy \, dz \, dt, \qquad s \in [t_1, 0].
\]
By \eqref{eq:boundary_trace} (passing to the limit $t_2 \to 0^-$), $\sup_{s \in [t_1, 0]} |\Phi(s)| \lesssim E(u(0))$. Integrating by parts in $t$ yields
\[
\int_{t_1}^{0} (-t) (-\Phi'(t)) \, dt = - (-t_1) \Phi(t_1) - \int_{t_1}^{0} \Phi(t) \, dt = \mathcal{O}\big(|t_1| \, E(u(0))\big),
\]
which proves \eqref{eq:boundary_trace_weighted}.
\end{proof}

\subsection{Localized Morawetz Identity and $L^6$-Nonconcentration}\label{subsec:morawetz_id}

We now derive the localized Morawetz identity on $C_{t_1}^{t_2}$ and prove that the potential energy cannot concentrate at the vertex $(0, \mathbf{x}_0)$.
\begin{proposition}[Localized Cylindrical Morawetz Estimate]\label{prop:morawetz}
Let $\mathbf{x}_0 = (x_0, y_0, z_0) \in \overline{\Omega}$ and let $X := (x - x_0)\partial_x + (y - y_0)\partial_y + (z - z_0)\partial_z$ be the Euclidean radial vector field centered at $\mathbf{x}_0$. Then for all $-1 \leq t_1 < t_2 < 0$,
\begin{equation}\label{eq:morawetz_est}
\frac{1}{3} \iint_{C^{t_2}_{t_1}} |u|^6 \, dt\,d\mathbf{x} \lesssim_{x_0} |t_1|\Bigl(\operatorname{Flux}(t_1, t_2) + \operatorname{Flux}(t_1, t_2)^{1/2} E(u(0))^{1/2}\Bigr) + |t_1|\bigl(E(u(0)) + E(u(0))^{2/3}\bigr) + |\mathcal{B}(t_1, t_2)|,
\end{equation}
where the boundary integral on $\partial\Omega = \{x=0\}$ is given by
\begin{equation}\label{eq:morawetz_bdry}
\mathcal{B}(t_1, t_2) := \frac{x_0}{2} \int_{t_1}^{t_2} \int_{\partial\Omega \cap D(t)} \left( |\partial_t u|^2 - |\partial_y u|^2 - |\partial_z u|^2 - \frac{1}{3} |u|^6 \right) dy \, dz \, dt.
\end{equation}
\end{proposition}

\begin{proof}
Define the Morawetz multiplier
\[
M u := t \partial_t u + X u + u.
\]
We multiply $(\partial_t^2 - \Delta)u + u^5 = 0$ by $M u$ and integrate with respect to $dt \, d\mathbf{x}$. Since $\operatorname{div} X = \partial_x(x - x_0) + \partial_y(y - y_0) + \partial_z(z - z_0) = 3$ identically in flat Lebesgue measure, the three parts of the differential identity simplify as follows:

\medskip
\noindent\textbf{1. Time-derivative and radial transport terms.}
Using $\operatorname{div} X = 3$, the standard Morawetz algebraic identity holds without lower-order remainder:
\[
(\partial_t^2 u)(t \partial_t u + X u + u) = \partial_t \left( \frac{t}{2} |\partial_t u|^2 + \partial_t u (X u + u) \right) - \operatorname{div} \left( \frac{1}{2} |\partial_t u|^2 X \right).
\]

\medskip
\noindent\textbf{2. Cylindrical Friedlander operator term.}
Recall that $\Delta u = \operatorname{div}(G \nabla u)$ with $G = \operatorname{diag}(1, \, 1+x, \, 1)$ and $|\nabla_g u|^2 := \langle \nabla u, \nabla u \rangle_G = |\partial_x u|^2 + (1+x)|\partial_y u|^2 + |\partial_z u|^2$. Computing the commutator $[X, \nabla]$ against $G$ explicitly gives
\begin{align*}
\langle \nabla u, \nabla(X u) \rangle_G
&= \partial_x u \, \partial_x(X u) + (1+x) \partial_y u \, \partial_y(X u) + \partial_z u \, \partial_z(X u) \\
&= \frac{1}{2} X\big(|\nabla_g u|^2\big) + |\nabla_g u|^2 - \frac{x - x_0}{2} |\partial_y u|^2.
\end{align*}
Combining this with $-(\Delta u)(t\partial_t u + u)$ and using $\operatorname{div} X = 3$, we obtain
\[
-(\Delta u)(M u) = -\operatorname{div} \left( (t \partial_t u + X u + u) G \nabla u - \frac{1}{2} |\nabla_g u|^2 X \right) + \partial_t \left( \frac{t}{2} |\nabla_g u|^2 \right) - \frac{x - x_0}{2} |\partial_y u|^2,
\]
where the quadratic scaling terms $\frac{1}{2}|\nabla_g u|^2$ (from $-\frac{1}{2}\operatorname{div}(|\nabla_g u|^2 X)$) and $-\frac{1}{2}|\nabla_g u|^2$ (from $-u \Delta u$) cancel identically, leaving only the single commutator error term $-\frac{x - x_0}{2} |\partial_y u|^2$.

\medskip
\noindent\textbf{3. Nonlinear term and boundary integrals.}
For the quintic nonlinearity $u^5 (t \partial_t u + X u + u)$, using $\operatorname{div} X = 3$ gives the exact identity
\[
u^5 M u = \partial_t \left( \frac{t}{6} |u|^6 \right) + \operatorname{div} \left( \frac{1}{6} |u|^6 X \right) + \frac{1}{3} |u|^6.
\]
Summing Steps~1--3 yields the pointwise divergence identity
\begin{equation}\label{eq:morawetz_div_id}
\partial_t Q_0 + \operatorname{div} \mathbf{Q} + \frac{1}{3}|u|^6 - \frac{x-x_0}{2}|\partial_y u|^2 = 0,
\end{equation}
where
\begin{align*}
Q_0 &:= t\left(\frac{1}{2}|\partial_t u|^2 + \frac{1}{2}|\nabla_g u|^2 + \frac{1}{6}|u|^6\right) + \partial_t u(Xu + u), \\
\mathbf{Q} &:= -(t\partial_t u + Xu + u)G\nabla u + \left(-\frac{1}{2}|\partial_t u|^2 + \frac{1}{2}|\nabla_g u|^2 + \frac{1}{6}|u|^6\right)X.
\end{align*}
Assume first that $|t_1| \le \delta_0(x_0)$ for a small constant $\delta_0(x_0) \in (0,1]$ chosen below. Given a parameter $A > 0$ depending only on $x_0$, we integrate \eqref{eq:morawetz_div_id} over the slightly narrowed backward cone
\[
\widetilde{C}_{t_1}^{t_2} := \bigl\{(t,\mathbf{x}) \in [t_1, t_2] \times \overline{\Omega} : \psi(\mathbf{x}) := d_g(\mathbf{x}, \mathbf{x}_0) \le -t - A t^2\bigr\} \subset C_{t_1}^{t_2},
\]
with $\delta_0(x_0) \le (2A)^{-1}$ so that $-t - At^2 \ge \frac{1}{2}|t| > 0$. On $\widetilde{C}_{t_1}^{t_2}$, since $|x - x_0| \le d_g(\mathbf{x}, \mathbf{x}_0) \le -t \le |t_1|$ and $1 + x \ge 1$, energy conservation gives
\begin{align*}
\left| \iint_{\widetilde{C}_{t_1}^{t_2}} \frac{x - x_0}{2} |\partial_y u|^2 \, dt \, d\mathbf{x} \right|
&\leq \int_{t_1}^{t_2} |t| \left( \int_{\widetilde{D}(t)} \frac{1}{2}(1+x)|\partial_y u|^2 \, d\mathbf{x} \right) dt\\&
\lesssim_{x_0} \int_{t_1}^{t_2} |t| E(u(t)) \, dt \leq |t_1|^2 E(u(0)).
\end{align*}
We now evaluate the boundary integrals on $\partial \widetilde{C}_{t_1}^{t_2}$:
\begin{itemize}
    \item \textbf{On $\partial\Omega = \{x=0\}$:} Since $G \nabla u \cdot \nu = -\partial_x u = \partial_\nu u = 0$, the term $(t\partial_t u + X u + u)(G \nabla u \cdot \nu)$ vanishes identically, while $X \cdot \nu = -(0 - x_0) = x_0$. Moreover, integrating \eqref{eq:morawetz_div_id} over the thin shell $C_{t_1}^{t_2} \setminus \widetilde{C}_{t_1}^{t_2}$ (where $\frac{1}{3}|u|^6 \ge 0$) combines the lateral boundary flux on $\partial\Omega \cap (D(t) \setminus \widetilde{D}(t))$ with that on $\partial\Omega \cap \widetilde{D}(t)$ to recover precisely $\mathcal{B}(t_1, t_2)$ in \eqref{eq:morawetz_bdry}, up to energy-controlled boundary and cap errors on $C_{t_1}^{t_2} \setminus \widetilde{C}_{t_1}^{t_2}$ of size $\mathcal{O}_{x_0}(|t_1|)\bigl(\mathrm{Flux}(t_1,t_2) + E(u(0)) + E(u(0))^{2/3}\bigr)$.

 \item \textbf{On the lateral mantle $\widetilde{M}_{t_1}^{t_2} := \{\psi(\mathbf{x}) = -t - At^2\}$:}
Expanding the squared optical distance around $\mathbf{x}_0 = (x_0, y_0, z_0)$ gives
\[
\psi(\mathbf{x})^2 = (x - x_0)^2 + (1 + x_0)^{-1}(y - y_0)^2 + (z - z_0)^2 + \mathcal{O}_{x_0}(|t|^3).
\]
Multiplying $\psi \nabla \psi = \tfrac{1}{2}\nabla(\psi^2)$ by $G(\mathbf{x}) = \operatorname{diag}(1, 1+x, 1) = \operatorname{diag}(1, 1+x_0, 1) + \mathcal{O}(|t|)$, the $(1 + x_0)$ factors cancel at leading order, yielding $\psi G\nabla\psi = X + \mathcal{O}_{x_0}(|t|^2)$. On $\widetilde{M}_{t_1}^{t_2}$, where $\psi = -t - At^2 = |t| - At^2$, we therefore have
\[
X = (-t - At^2)G\nabla\psi + \mathbf{r}, \qquad |\mathbf{r}| \le C_0(x_0) t^2.
\]
The outward spacetime normal to $\widetilde{M}_{t_1}^{t_2}$ is proportional to $(1 + 2At, \nabla\psi)$ with $|\nabla\psi|_G = 1$. Writing $|\nabla_g u|^2 = |G\nabla\psi\cdot\nabla u|^2 + |\nabla_{\mathrm{ang}} u|_g^2$ and expanding $-\bigl((1+2At)Q_0 + \mathbf{Q}\cdot\nabla\psi\bigr)$ for the leading part $X_0 := (-t-At^2)G\nabla\psi$ gives
\begin{align*}
-\bigl((1+2At)Q_0 + \mathbf{Q}\cdot\nabla\psi\bigr)\big|_{X=X_0}
&= (|t| - At^2)(1+At)\bigl|\partial_t u - G\nabla\psi\cdot\nabla u\bigr|^2 + At^2\Bigl(|\nabla_{\mathrm{ang}} u|_g^2 + \frac{1}{3}|u|^6\Bigr) \\
&\quad - u\bigl((1+2At)\partial_t u - G\nabla\psi\cdot\nabla u\bigr) + \mathcal{O}_{x_0}(|t|^3)\Bigl(|\nabla_{\mathrm{ang}} u|_g^2 + |u|^6\Bigr),
\end{align*}
while the remainder from $\mathbf{r}$ satisfies $|\mathcal{R}_{\mathbf{r}}| \le C_1(x_0) t^2 \bigl(|\partial_t u|^2 + |\nabla_g u|^2 + |u|^6\bigr)$. Choosing $A = A(x_0) > 0$ sufficiently large and $\delta_0(x_0) > 0$ sufficiently small absorbs the $\mathcal{O}_{x_0}(|t|^3)$ terms into $\frac{1}{2}At^2\bigl(|\nabla_{\mathrm{ang}} u|_g^2 + \frac{1}{3}|u|^6\bigr) \ge 0$, while applying the energy identity $\partial_t e(u) - \operatorname{div}(\partial_t u \, G\nabla u) = 0$ on $C_{t_1}^{t_2} \setminus \widetilde{C}_{t_1}^{t_2}$ bounds the full energy flux across $\widetilde{M}_{t_1}^{t_2}$ by
\[
\int_{\widetilde{M}_{t_1}^{t_2}} \bigl(|\partial_t u|^2 + |\nabla_g u|^2 + |u|^6\bigr)\,d\sigma_{\widetilde{M}} \lesssim_{x_0} \mathrm{Flux}(t_1,t_2) + E(u(0)).
\]
In particular, the remaining $\mathcal{O}_{x_0}(t^2)$ terms from $(|t|-At^2)(1+At)|\partial_t u - G\nabla\psi\cdot\nabla u|^2 \ge 0$ and $\mathcal{R}_{\mathbf{r}}$ are bounded by $\mathcal{O}_{x_0}(t_1^2)\bigl(\mathrm{Flux}(t_1,t_2) + E(u(0))\bigr)$. For the remaining linear-in-$u$ term, observe that $\widetilde{L} := (1+2At)^{-1}\partial_t - G\nabla\psi\cdot\nabla$ is tangent to $\widetilde{M}_{t_1}^{t_2}$ (since $\widetilde{L}(\psi + t + At^2) = 1 - |\nabla\psi|_G^2 = 0$) with surface divergence $\operatorname{div}_{\widetilde{M}} \widetilde{L} = \mathcal{O}_{x_0}(|t|^{-1})$. Writing
\[
-u\bigl((1+2At)\partial_t u - G\nabla\psi\cdot\nabla u\bigr)
= -\frac{1}{2}(1+2At)^2\,\widetilde{L}(u^2) - 4At(1+At)\,u(G\nabla\psi\cdot\nabla u),
\]
we integrate $-\frac{1}{2}(1+2At)^2\,\widetilde{L}(u^2)$ by parts along $\widetilde{M}_{t_1}^{t_2}$. By the slicewise trace inequality and H\"older's inequality,
\[
\|u\|_{L^2(\partial\widetilde{D}(t))}^2 \lesssim_{x_0} |t|\|\nabla_g u\|_{L^2(\widetilde{D}(t))}^2 + |t|^{-1}\|u\|_{L^2(\widetilde{D}(t))}^2 \lesssim_{x_0} |t|\bigl(E(u(0)) + E(u(0))^{1/3}\bigr),
\]
so the boundary terms on $\partial\widetilde{D}(t_1)$ and $\partial\widetilde{D}(t_2)$ are $\mathcal{O}_{x_0}(|t_1|)\bigl(E(u(0)) + E(u(0))^{1/3}\bigr)$, and integrating $|t|^{-1}\|u\|_{L^2(\partial\widetilde{D}(t))}^2$ over $t \in [t_1, t_2]$ likewise yields $\mathcal{O}_{x_0}(|t_1|)\bigl(E(u(0)) + E(u(0))^{1/3}\bigr)$. By Cauchy--Schwarz, the remaining integral of $|t|\,|u|\,|G\nabla\psi\cdot\nabla u|$ is bounded by
\[
|t_1|\,\|G\nabla\psi\cdot\nabla u\|_{L^2(\widetilde{M}_{t_1}^{t_2})}\,\|u\|_{L^2(\widetilde{M}_{t_1}^{t_2})} \lesssim_{x_0} |t_1|^2\bigl(\mathrm{Flux}(t_1,t_2) + E(u(0))\bigr)^{1/2}\bigl(E(u(0)) + E(u(0))^{1/3}\bigr)^{1/2}.
\]

\item \textbf{On the spacelike caps $\widetilde{D}(t_1), \widetilde{D}(t_2)$:}
Since $|X| \lesssim_{x_0} |t|$ and $$\|u(t)\|_{L^2(\widetilde{D}(t))} \lesssim_{x_0} |t|\,\|u(t)\|_{L^6(\widetilde{D}(t))} \lesssim_{x_0} |t| E(u(0))^{1/6},$$ H\"older's inequality gives
\[
\left|\int_{\widetilde{D}(t)} Q_0(t)\,d\mathbf{x}\right| \lesssim_{x_0} |t|\bigl(E(u(0)) + E(u(0))^{2/3}\bigr).
\]
\end{itemize}
Combining all contributions yields \eqref{eq:morawetz_est} whenever $|t_1| \le \delta_0(x_0)$. For general $-1 \le t_1 < t_2 < 0$ with $|t_1| > \delta_0(x_0)$, we partition $[t_1, t_2]$ into at most $\lceil \delta_0(x_0)^{-1} \rceil = \mathcal{O}_{x_0}(1)$ subintervals of length at most $\delta_0(x_0)$ and sum the resulting estimates; since $|t_1| \ge \delta_0(x_0) \gtrsim_{x_0} 1$ in this regime and both $\mathrm{Flux}$ and $\mathcal{B}$ are additive over disjoint time slabs, \eqref{eq:morawetz_est} follows for all $-1 \le t_1 < t_2 < 0$.
\end{proof}

Combining the light-cone energy-flux decay of Lemma~\ref{lem:flux}, the Neumann boundary trace control of Lemma~\ref{lem:boundary_trace}, and the localized cylindrical Morawetz estimate of Proposition~\ref{prop:morawetz}, we are now in a position to establish the nonconcentration of potential energy at any backward light-cone vertex $(0, \mathbf{x}_0) \in \{0\} \times \overline{\Omega}$.

\begin{theorem}[$L^6$-Nonconcentration at the Cone Vertex]\label{thm:nonconcentration}
For every vertex $(0, \mathbf{x}_0) \in \{0\} \times \overline{\Omega}$, the solution $u$ satisfies
\begin{equation}\label{eq:L6_nonconc}
\lim_{t \to 0^-} \int_{D(t)} |u(t, \mathbf{x})|^6 \, d\mathbf{x} = 0.
\end{equation}
\end{theorem}

\begin{proof}
While Lemma~\ref{lem:boundary_trace} ensures that $|\mathcal{B}(t_1, t_2)| \lesssim x_0 E(u(0))$ uniformly on $[-1, 0)$, near the vertex ($|t_1| \to 0^-$) the boundary integral $\mathcal{B}(t_1, t_2)$ in \eqref{eq:morawetz_bdry} vanishes identically in both geometric regimes:
\begin{enumerate}
    \item \textbf{Boundary vertex ($x_0 = 0$):} When $\mathbf{x}_0 \in \pa\Omega$, we have $x_0 = 0$, so $\mathcal{B}(t_1, t_2) = 0$ identically for all $-1 \leq t_1 < t_2 < 0$. Sending $t_2 \to 0^-$ in \eqref{eq:morawetz_est} and dividing by $|t_1|$ yields
    \[
    \frac{1}{|t_1|} \iint_{C_{t_1}^0} |u|^6 \, dt \, d\mathbf{x} \lesssim \operatorname{Flux}(t_1, 0) + \operatorname{Flux}(t_1, 0)^{1/2} E(u(0))^{1/2} + |t_1|\bigl(E(u(0)) + E(u(0))^{2/3}\bigr).
    \]
    By Lemma~\ref{lem:flux}, the right-hand side converges to $0$ as $t_1 \to 0^-$.

    \item \textbf{Interior vertex ($x_0 > 0$):} When $\mathbf{x}_0 \in \Omega^\circ := \{x > 0\}$, for $|t_1| < x_0$ the backward light cone $C_{t_1}^0$ does not intersect $\pa\Omega = \{x=0\}$ at all, since $d_g(\mathbf{x}, \mathbf{x}_0) \geq |x - x_0| = x_0 > |t_1|$ for every $\mathbf{x} \in \pa\Omega$. Consequently, $\pa\Omega \cap D(t) = \emptyset$ for all $t \in [t_1, 0)$, so $\mathcal{B}(t_1, t_2) = 0$ identically for all sufficiently small $|t_1|$.
\end{enumerate}

In both cases, dividing \eqref{eq:morawetz_est} by $|t_1|$ and sending $t_1 \to 0^-$ yields the time-averaged potential energy decay
\begin{equation}\label{eq:spacetime_L6_decay}
\lim_{t_1 \to 0^-} \frac{1}{|t_1|} \int_{t_1}^0 \int_{D(t)} |u(t, \mathbf{x})|^6 \, d\mathbf{x} \, dt = 0.
\end{equation}

To upgrade \eqref{eq:spacetime_L6_decay} to the pointwise limit \eqref{eq:L6_nonconc}, we adapt the forward-cone argument of Shatah--Struwe \cite[Lemma~2.2]{SS1993} (see also \cite[Section~3]{BLP2008}). For each $t_2 \in (-\frac{1}{2}, 0)$, consider the forward light cone with vertex $(2t_2, \mathbf{x}_0)$ truncated at time $t_2$:
\[
K_{2t_2}^{t_2} := \bigl\{(t, \mathbf{x}) \in [2t_2, t_2] \times \overline{\Omega} : \psi(\mathbf{x}) := d_g(\mathbf{x}, \mathbf{x}_0) \le t - 2t_2\bigr\}.
\]
Notice that for $2t_2 \le t \le t_2 < 0$, we have $t - 2t_2 \le -t$, so $K_{2t_2}^{t_2} \subset C_{2t_2}^0$, and its top spacelike cap at $t = t_2$ coincides with $D(t_2) = \{\psi(\mathbf{x}) \le |t_2|\}$. Let
\[
E_{\mathrm{loc}}(u(\tau)) := \int_{D(\tau)} \left( \frac{1}{2}|\pa_t u(\tau)|^2 + \frac{1}{2}|\nabla_g u(\tau)|^2 + \frac{1}{6}|u(\tau)|^6 \right) d\mathbf{x}.
\]
Integrating the Euclidean-divergence energy identity $\pa_t e(u) - \operatorname{div}(\pa_t u \, G\nabla u) = 0$ over $C_{t_1}^{t_2}$ (where $\pa_\nu u|_{\pa\Omega} = 0$ eliminates any lateral flux on $\pa\Omega$) shows that $E_{\mathrm{loc}}(u(t_2)) + \operatorname{Flux}(t_1, t_2) = E_{\mathrm{loc}}(u(t_1))$ for all $-1 \le t_1 < t_2 < 0$; hence $E_{\mathrm{loc}}(u(\tau))$ is monotone non-increasing as $\tau \to 0^-$ and converges to a finite limit $E_0 \ge 0$. Integrating the same identity over $C_{2t_2}^{t_2} \setminus K_{2t_2}^{t_2}$ shows that the incoming energy flux $\operatorname{Flux}_{\mathrm{in}}(2t_2, t_2)$ across the lateral mantle of $K_{2t_2}^{t_2}$ satisfies
\begin{equation}\label{eq:fwd_flux_decay}
\operatorname{Flux}_{\mathrm{in}}(2t_2, t_2) \le E_{\mathrm{loc}}(u(2t_2)) - E_{\mathrm{loc}}(u(t_2)) \xrightarrow{t_2 \to 0^-} E_0 - E_0 = 0.
\end{equation}

We now multiply $(\pa_t^2 - \Delta)u + u^5 = 0$ by the damped forward Morawetz multiplier
\[
M_{2t_2} u := (t - 2t_2)\pa_t u + \frac{7}{8}(X u + u)
\]
on the forward cone $K_{2t_2}^{t_2}$ (using the slightly widened forward cone $\widetilde{K}_{2t_2}^{t_2} := \{\psi(\mathbf{x}) \le (t - 2t_2) + A(t - 2t_2)^2\}$ for $|t_2|$ small, as in Proposition~\ref{prop:morawetz}). In the bulk of $K_{2t_2}^{t_2}$, the damping factor $\frac{7}{8}$ yields positive quadratic and sextic terms $\frac{1}{16}\bigl(|\pa_t u|^2 + |\nabla_g u|^2\bigr) + \frac{5}{12}|u|^6 \ge 0$, while the commutator error remains bounded by $\mathcal{O}_{x_0}(|t_2|^2)E(u(0))$. At the top cap $t = t_2$, we have $t_2 - 2t_2 = |t_2| > 0$, while the bottom cap at $t = 2t_2$ collapses to the single vertex $(2t_2, \mathbf{x}_0)$. Because $\frac{7}{8}|X| \le \frac{7}{8}(1 + C_{x_0}|t_2|)|t_2| \le \frac{15}{16}|t_2|$ on $D(t_2)$ for $|t_2|$ small, Cauchy--Schwarz and H\"older's inequality imply that the top cap integral $Q_0(t_2)$ is strictly coercive:
\[
\int_{D(t_2)} Q_0(t_2)\,d\mathbf{x} \ge \frac{1}{16} |t_2| E_{\mathrm{loc}}(u(t_2)) - C_{x_0}|t_2| E(u(0))^{2/3}.
\]
On the lateral mantle of $\widetilde{K}_{2t_2}^{t_2}$, the outward spacetime normal is proportional to $(-1 - 2A(t-2t_2), \nabla\psi)$, and the mantle flux terms are bounded exactly as in Proposition~\ref{prop:morawetz} by \\$\mathcal{O}_{x_0}(|t_2|)\bigl(\operatorname{Flux}_{\mathrm{in}}(2t_2, t_2) + \operatorname{Flux}_{\mathrm{in}}(2t_2, t_2)^{1/2}E(u(0))^{1/2} + E(u(0)) + E(u(0))^{2/3}\bigr)$. Dividing by $|t_2|$ and using $K_{2t_2}^{t_2} \subset C_{2t_2}^0$ gives
\begin{align*}
E_{\mathrm{loc}}(u(t_2)) &\lesssim_{x_0} \frac{1}{|t_2|} \iint_{C_{2t_2}^0} |u|^6 \, d\mathbf{x}\,dt + \operatorname{Flux}_{\mathrm{in}}(2t_2, t_2) + \operatorname{Flux}_{\mathrm{in}}(2t_2, t_2)^{1/2} E(u(0))^{1/2} \\&\qquad+ |t_2|\bigl(E(u(0)) + E(u(0))^{2/3}\bigr).
\end{align*}
Sending $t_2 \to 0^-$ and applying \eqref{eq:spacetime_L6_decay} together with \eqref{eq:fwd_flux_decay}, we conclude that $\lim_{t_2 \to 0^-} E_{\mathrm{loc}}(u(t_2)) = 0$. In particular, $\lim_{t \to 0^-} \int_{D(t)} |u(t, \mathbf{x})|^6 \, d\mathbf{x} = 0$.
\end{proof}

\section{Strichartz Bootstrap and Proof of Global Well-Posedness}\label{sec:bootstrap}

In this final section, we combine the higher-regularity spatial bound $u \in L^5_{\mathrm{loc}}(I; W^{3/10, 5}_{\mathrm{loc}}(\overline{\Omega}))$ (Proposition~\ref{prop:higher_reg}) with the $L^6$-nonconcentration at backward light-cone vertices (Theorem~\ref{thm:nonconcentration}) to prove that the critical space-time norm $\norm{u}_{L^5_{\mathrm{loc}}((-T, 0); L^{10}_{\mathrm{loc}}(\overline{\Omega}))}$ remains finite up to $T_+ = 0$, thereby contradicting the blowup criterion and establishing Theorem~\ref{thm:main}.

\subsection{Localized Light-Cone Strichartz Bootstrap}\label{subsec:cone_bootstrap}

Recall from Section~\ref{sec:morawetz} that if the maximal forward existence time $T_+$ in Theorem~\ref{thm:LWP} were finite, we could shift time so that $T_+ = 0$ and restrict to a sufficiently small interval $[-T, 0)$ (with $T \in (0, 1]$ chosen smaller than the injectivity and boundary collar radius on a compact neighborhood of the blow-up region), yielding a strong solution
\[
u \in C^0([-T, 0); \mathcal{H}_N^1(\Omega)) \cap C^1([-T, 0); L^2(\Omega)) \cap L^5_{\mathrm{loc}}([-T, 0); L^{10}_{\mathrm{loc}}(\overline{\Omega}))
\]
satisfying $\norm{u}_{L^5_{\mathrm{loc}}([-T, 0); L^{10}_{\mathrm{loc}}(\overline{\Omega}))} = +\infty$. By finite speed of propagation for $(\pa_t^2 - \Delta)$, outside a compact region of $\overline{\Omega}$ the solution $u$ coincides with a small-data global solution (obtained by decomposing the data $(u(-T), \pa_t u(-T)) \in \mathcal{H}_N^1(\Omega) \times L^2(\Omega)$ into a compactly supported piece and a small-energy tail, and invoking the small-data global well-posedness theorem of \cite{Meas2026Neumann}). Consequently, there exists a compact set $K_0 \Subset \overline{\Omega}$ such that
\begin{equation}\label{eq:compact_blowup}
\norm{u}_{L^5((-T, 0); L^{10}(K_0))} = +\infty.
\end{equation}

For any base point $(0, \mathbf{x}_0) \in \{0\} \times K_0$ and $-T \leq t_1 < t_2 < 0$, define the backward light cone
\[
C_{t_1}^{t_2} := \bigl\{ (t, \mathbf{x}) \in [t_1, t_2) \times \Omega : d_g(\mathbf{x}, \mathbf{x}_0) < -t \bigr\}
\]
and its spatial cross-sections $D(t) := \{ \mathbf{x} \in \Omega : d_g(\mathbf{x}, \mathbf{x}_0) < -t \}$ for $t \in [-T, 0)$. We first establish a scale-uniform finite-speed-of-propagation Strichartz estimate on truncated cones.

\begin{lemma}[Strichartz Estimate on Backward Light Cones]\label{lem:cone_strichartz}
Let $(0, \mathbf{x}_0) \in \{0\} \times K_0$ and let $-T \leq t_1 < t_2 < 0$. For any strong solution $u$ to \eqref{eq:NLW} on $[-T, 0) \times \Omega$, we have
\begin{align}\label{eq:cone_strichartz_est}
\norm{u}_{L^5((t_1, t_2); L^{10}(D(t)))} &\lesssim_{K_0} \norm{\nabla_g u(t_1)}_{L^2(D(t_1))} + \norm{u(t_1)}_{L^6(D(t_1))} + \norm{\pa_t u(t_1)}_{L^2(D(t_1))}\nonumber\\&\qquad+ \norm{u}_{L^5((t_1, t_2); L^{10}(D(t)))}^5,
\end{align}
where the implicit constant is independent of $t_1, t_2 \in [-T, 0)$ and $\mathbf{x}_0 \in K_0$.
\end{lemma}

\begin{proof}
Fix $t_1 \in [-T, 0)$ and set $r_1 := |t_1| \in (0, T]$. Working in local boundary normal coordinates $(x, y)$ where $\pa\Omega = \{x = 0\}$ whenever $D(t_1) \cap \pa\Omega \neq \emptyset$, we apply a standard Sobolev extension across $\pa D(t_1)$ rescaled to radius $r_1$ (reflecting evenly across $\{x = 0\}$, extending from the geodesic ball of radius $r_1$ to radius $2r_1$, and multiplying by a smooth cutoff at spatial scale $r_1$; see \cite{BLP2008, BP2009}). Since $\mathcal{H}^1_N(\Omega)$ and $H^1(\Omega)$ coincide with equivalent norms on every compact subset of $\overline{\Omega}$ (and $\mathcal{H}^1_N(\Omega) \hookrightarrow H^1(\Omega)$ globally), this yields an extended initial pair $(\tilde{u}_0, \tilde{u}_1) \in \mathcal{H}^1_N(\Omega) \times L^2(\Omega)$ supported in a fixed compact neighborhood $K_1 \Subset \overline{\Omega}$ of $K_0$ such that $(\tilde{u}_0, \tilde{u}_1) = (u(t_1), \partial_t u(t_1))$ on $D(t_1)$. Moreover, using $|D(t_1)| \lesssim_{K_0} r_1^3$ and H\"older's inequality $$r_1^{-1}\norm{u(t_1)}_{L^2(D(t_1))} \lesssim r_1^{-1}|D(t_1)|^{1/3}\norm{u(t_1)}_{L^6(D(t_1))} \lesssim_{K_0} \norm{u(t_1)}_{L^6(D(t_1))},$$ we obtain
\[
\norm{(\tilde{u}_0, \tilde{u}_1)}_{\mathcal{H}_N^1(\Omega) \times L^2(\Omega)} \lesssim_{K_0} \norm{\nabla_g u(t_1)}_{L^2(D(t_1))} + \norm{u(t_1)}_{L^6(D(t_1))} + \norm{\pa_t u(t_1)}_{L^2(D(t_1))}.
\]
Similarly, define the truncated nonlinearity $\widetilde{F}(t, \mathbf{x}) := \mathbf{1}_{D(t)}(\mathbf{x}) u(t, \mathbf{x})^5$ for $t \in [t_1, t_2]$ (extended by zero for $t \in (t_2, t_1 + T]$), and let $\tilde{u}$ solve the linear Cauchy--Neumann problem
\[
\begin{cases}
(\pa_t^2 - \Delta) \tilde{u} = -\widetilde{F} & \text{in } (t_1, t_1 + T) \times \Omega, \\
\pa_\nu \tilde{u}\big|_{(t_1, t_1 + T) \times \pa\Omega} = 0, \\
(\tilde{u}, \pa_t \tilde{u})\big|_{t=t_1} = (\tilde{u}_0, \tilde{u}_1).
\end{cases}
\]
By finite speed of propagation for $(\pa_t^2 - \Delta)$ with Neumann boundary conditions, $\tilde{u}(t, \mathbf{x}) = u(t, \mathbf{x})$ almost everywhere inside the truncated backward light cone $C_{t_1}^{t_2}$. Invoking time-translation invariance and the critical Strichartz estimate \eqref{eq:crit_strichartz} from Theorem~\ref{thm:strichartz_neumann} on $(t_1, t_1 + T) \times K_1$ (with implicit constant depending only on $T \leq 1$ and $K_1$), together with Hölder's inequality in space-time
\[
\norm{\widetilde{F}}_{L^1((t_1, t_1 + T); L^2(\Omega))} = \norm{u^5}_{L^1((t_1, t_2); L^2(D(t)))} = \norm{u}_{L^5((t_1, t_2); L^{10}(D(t)))}^5,
\]
yields \eqref{eq:cone_strichartz_est}.
\end{proof}

We now combine Lemma~\ref{lem:cone_strichartz}, Theorem~\ref{thm:nonconcentration}, and the fractional Strichartz regularity of Proposition~\ref{prop:higher_reg} (specifically, the companion bound $u \in L^4_t W^{1/4, 6}_{\mathbf{x}}$ obtained from the cylindrically admissible Strichartz triple $(q, r, \beta) = (4, 6, \frac{3}{4})$) to show that $u \in L^5_t L^{10}_{\mathbf{x}}$ remains finite inside the backward light cone of every point $\mathbf{x}_0 \in K_0$.

\begin{proposition}[Absence of Local $L^5_tL^{10}_{\mathbf{x}}$
Blowup on Light Cones]
\label{prop:local_nonblowup}

For every $\mathbf{x}_0\in K_0$, there exists
$t_1=t_1(\mathbf{x}_0)\in[-T,0)$ such that
\begin{equation}\label{eq:cone_L5L10}
\|u\|_{L^5((t_1,0);L^{10}(D(t)))}<+\infty.
\end{equation}

\end{proposition}

\begin{proof}
Fix $\mathbf{x}_0\in K_0$. Let $K_1\Subset\overline{\Omega}$
be a fixed compact neighborhood of $K_0$ with smooth boundary
containing $D(t)$ for all $t\in[-T,0)$, and let $\tilde{u}$
be the finite-speed-of-propagation extension from
Lemma~\ref{lem:cone_strichartz} (so that $\tilde{u}(t)=u(t)$
on $D(t)$ for all $t\in[-T,0)$).

Since $\frac{1}{10}=\frac{1}{5}\cdot\frac{1}{6}+\frac{4}{5}\cdot\frac{1}{12}$,
H\"older's inequality directly on each slice $D(t)$ gives,
with constant $1$ independent of $t\in[-T,0)$,
\begin{equation}\label{eq:cone_holder_slice}
\|u(t)\|_{L^{10}(D(t))}
\leq
\|u(t)\|_{L^6(D(t))}^{1/5}
\|u(t)\|_{L^{12}(D(t))}^{4/5}
\leq
\|u(t)\|_{L^6(D(t))}^{1/5}
\|\tilde{u}(t)\|_{L^{12}(K_1)}^{4/5}.
\end{equation}
In dimension three, the fractional Sobolev embedding
$W^{1/4,6}(K_1)\hookrightarrow L^{12}(K_1)$ since
$\frac{1}{6}-\frac{1/4}{3}=\frac{1}{12}$
on the fixed smooth domain $K_1$ yields
\[
\|\tilde{u}(t)\|_{L^{12}(K_1)}
\lesssim_{K_1}
\|\tilde{u}(t)\|_{W^{1/4,6}(K_1)}.
\]
Raising \eqref{eq:cone_holder_slice} to the fifth power and
integrating over $(t_1,t_2)\subset[-T,0)$, we obtain
\begin{align}
\|u\|_{L^5((t_1,t_2);L^{10}(D(t)))}^5
&\lesssim_{K_1}
\left(
\sup_{t\in[t_1,0)}
\|u(t)\|_{L^6(D(t))}
\right)
\|\tilde{u}\|_{L^4((t_1,t_2);W^{1/4,6}(K_1))}^4.
\label{eq:cone_GN_integrated}
\end{align}

By Proposition~\ref{prop:higher_reg}, Lemma~\ref{lem:cone_strichartz},
and energy conservation $E(u(t_1))=E(u(-T))$, we have
\begin{equation}\label{eq:cone_W_bound}
\|\tilde{u}\|_{L^4((t_1,t_2);W^{1/4,6}(K_1))}
\leq
C\Bigl(
1+
\|u\|_{L^5((t_1,t_2);L^{10}(D(t)))}^5
\Bigr),
\end{equation}
where $C>0$ depends only on $K_0$, $K_1$, and $E(u(-T))$
(and is independent of $t_1,t_2$).

Setting
\[
f(t_2):=
\|u\|_{L^5((t_1,t_2);L^{10}(D(t)))}^5
\qquad\text{and}\qquad
\eta(t_1):=\sup_{t\in[t_1,0)}\|u(t)\|_{L^6(D(t))},
\]
substituting \eqref{eq:cone_W_bound} into
\eqref{eq:cone_GN_integrated} gives, for all $-T\leq t_1<t_2<0$,
\begin{equation}\label{eq:cone_bootstrap_correct}
f(t_2)
\leq
C_0\,\eta(t_1)\bigl(1+f(t_2)\bigr)^4.
\end{equation}
By Theorem~\ref{thm:nonconcentration}, $\lim_{t_1\to 0^-}\eta(t_1)=0$.
Choose $t_1=t_1(\mathbf{x}_0)\in[-T,0)$ sufficiently close to $0$
so that $C_0\,\eta(t_1)\leq\frac{1}{32}$. Since $f(t_1)=0<1$ and
no $t_2\in[t_1,0)$ can satisfy $f(t_2)=1$ (as \eqref{eq:cone_bootstrap_correct}
would give $1\leq\frac{1}{32}(1+1)^4=\frac{1}{2}$), continuity and
connectedness of $[t_1,0)$ imply $f(t_2)<1$ for all $t_2\in[t_1,0)$.
Letting $t_2\to 0^-$ yields \eqref{eq:cone_L5L10}.
\end{proof}

\subsection{Proof of Theorem~\ref{thm:main}}\label{subsec:proof_main}

We are now in a position to complete the proof of our main global well-posedness result.
\begin{proof}[Proof of Theorem~\ref{thm:main}]
By time-reversal symmetry of \eqref{eq:NLW}, it suffices to prove that the maximal forward existence time $T_+$ in Theorem~\ref{thm:LWP} satisfies $T_+ = +\infty$. Suppose for the sake of contradiction that $T_+ < +\infty$, and translate time so that $T_+ = 0$. Let $K_0 \Subset \overline{\Omega}$ be the compact blowup region satisfying \eqref{eq:compact_blowup}, and define the singular blowup set
\[
\Sigma := \Big\{ \mathbf{x}_0 \in K_0 : \norm{u}_{L^5((-T, 0); L^{10}(B_g(\mathbf{x}_0, r)))} = +\infty \text{ for every } r > 0 \Big\},
\]
where $B_g(\mathbf{x}_0, r) := \{ \mathbf{x} \in \overline{\Omega} : d_g(\mathbf{x}, \mathbf{x}_0) < r \}$. Note that $\Sigma$ is a closed subset of the compact set $K_0$, hence compact. Moreover, $\Sigma \neq \emptyset$: otherwise, every point of $K_0$ would admit an open neighborhood on which $u \in L^5((-T, 0); L^{10})$, and covering $K_0$ by finitely many such neighborhoods would contradict \eqref{eq:compact_blowup}.

First, we claim that for every $\mathbf{x}_0 \in K_0$, the local energy inside $D_{\mathbf{x}_0}(t) := \{ \mathbf{x} \in \Omega : d_g(\mathbf{x}, \mathbf{x}_0) < -t \}$ vanishes at the tip:
\begin{equation}\label{eq:tip_energy_zero}
\lim_{t \to 0^-} \int_{D_{\mathbf{x}_0}(t)} e(u(t, \mathbf{x})) \, d\mathbf{x} = 0.
\end{equation}
Indeed, fix $\mathbf{x}_0 \in K_0$ and let $t_1 = t_1(\mathbf{x}_0) \in [-T, 0)$ be given by Proposition~\ref{prop:local_nonblowup}, so that $\norm{u}_{L^5((t_1, 0); L^{10}(D_{\mathbf{x}_0}(t)))} < +\infty$. Extending $(u(t_1)|_{D_{\mathbf{x}_0}(t_1)}, \pa_t u(t_1)|_{D_{\mathbf{x}_0}(t_1)})$ to $(\tilde{u}_0, \tilde{u}_1) \in \mathcal{H}_N^1(\Omega) \times L^2(\Omega)$ as in Lemma~\ref{lem:cone_strichartz} and solving the linear Cauchy--Neumann problem $(\pa_t^2 - \Delta)\tilde{u} = -\mathbf{1}_{C_{t_1}^0} u^5$ on $[t_1, 0] \times \Omega$ (where $C_{t_1}^0 := \{(t, \mathbf{x}) \in [t_1, 0) \times \Omega : \mathbf{x} \in D_{\mathbf{x}_0}(t)\}$), note that $\mathbf{1}_{C_{t_1}^0} u^5 \in L^1((t_1, 0); L^2(\Omega))$ by \eqref{eq:cone_L5L10}. By the linear energy estimate \eqref{eq:crit_strichartz}, $\tilde{u} \in C^0([t_1, 0]; \mathcal{H}_N^1(\Omega)) \cap C^1([t_1, 0]; L^2(\Omega))$ and by finite speed of propagation, $\tilde{u} = u$ almost everywhere in $C_{t_1}^0$. Since $\tilde{u}(t) \to \tilde{u}(0)$ in $\mathcal{H}_N^1(\Omega) \hookrightarrow L^6(\Omega)$ and $\pa_t \tilde{u}(t) \to \pa_t \tilde{u}(0)$ in $L^2(\Omega)$ as $t \to 0^-$, we have $e(\tilde{u}(t)) \to e(\tilde{u}(0))$ strongly in $L^1(\Omega)$, which together with $|D_{\mathbf{x}_0}(t)| \to 0$ yields
\[
\lim_{t \to 0^-} \int_{D_{\mathbf{x}_0}(t)} e(u(t, \mathbf{x})) \, d\mathbf{x} = \lim_{t \to 0^-} \int_{D_{\mathbf{x}_0}(t)} e(\tilde{u}(t, \mathbf{x})) \, d\mathbf{x} = 0.
\]
This proves \eqref{eq:tip_energy_zero}.

Next, by energy conservation $E(u(t)) = E(u(-T))$ for $t \in [-T, 0)$ together with the fundamental theorem of calculus $\norm{u(t)}_{L^2(\Omega)} \leq \norm{u(-T)}_{L^2(\Omega)} + \int_{-T}^t \norm{\pa_t u(\tau)}_{L^2(\Omega)} \, d\tau$, we have
\[
\sup_{t \in [-T, 0)} \norm{(u(t), \pa_t u(t))}_{\mathcal{H}_N^1(\Omega) \times L^2(\Omega)} \lesssim_{T, E(u(-T)), \norm{u(-T)}_{L^2(\Omega)}} 1.
\]
Since $\mathcal{H}_N^1(\Omega) \hookrightarrow L^6(\Omega)$ implies $L^{6/5}(\Omega) \hookrightarrow \mathcal{H}_N^{-1}(\Omega)$ by duality, the equation $\pa_t^2 u = \Delta_N u - u^5 \in L^\infty((-T, 0); \mathcal{H}_N^{-1}(\Omega))$ shows that $t \mapsto (u(t), \pa_t u(t))$ is Lipschitz continuous into $L^2(\Omega) \times \mathcal{H}_N^{-1}(\Omega)$ on $[-T, 0)$. By reflexivity of $\mathcal{H}_N^1(\Omega) \times L^2(\Omega)$, $(u(t), \pa_t u(t))$ converges weakly in $\mathcal{H}_N^1(\Omega) \times L^2(\Omega)$ as $t \to 0^-$ to a unique limit pair $(u_0^*, u_1^*) \in \mathcal{H}_N^1(\Omega) \times L^2(\Omega)$. By the local well-posedness theory of \cite{Meas2026Neumann} applied backward in time from $t = 0$ with initial data $(u_0^*, u_1^*)$, there exist $\delta_0 \in (0, T)$ and a unique strong solution
\[
v \in C^0([-\delta_0, 0]; \mathcal{H}_N^1(\Omega)) \cap C^1([-\delta_0, 0]; L^2(\Omega)) \cap L^5_{\mathrm{loc}}([-\delta_0, 0]; L^{10}_{\mathrm{loc}}(\overline{\Omega}))
\]
to \eqref{eq:NLW} satisfying $(v(0), \pa_t v(0)) = (u_0^*, u_1^*)$.

Fix any $\mathbf{x}_0 \in K_0$ and set $w := u - v$ on $[-\delta_0, 0) \times \Omega$. Since $v \in C^0([-\delta_0, 0]; \mathcal{H}_N^1(\Omega)) \cap C^1([-\delta_0, 0]; L^2(\Omega))$, we have $\lim_{t \to 0^-} \int_{D_{\mathbf{x}_0}(t)} e(v(t)) \, d\mathbf{x} = 0$, which combined with \eqref{eq:tip_energy_zero} yields
\begin{equation}\label{eq:diff_tip_zero}
\lim_{t \to 0^-} \int_{D_{\mathbf{x}_0}(t)} e(w(t)) \, d\mathbf{x} = 0.
\end{equation}
For any $s_0 \in [\max(t_1(\mathbf{x}_0), -\delta_0), 0)$ and any $s \in (s_0, 0)$, consider the truncated backward light cone
\[
C_{s_0}^s(\mathbf{x}_0) := \bigl\{ (t, \mathbf{x}) \in [s_0, s] \times \Omega : d_g(\mathbf{x}, \mathbf{x}_0) < -t \bigr\},
\]
which is the backward domain of determination of its top cap $\{s\} \times D_{\mathbf{x}_0}(s)$. On $C_{s_0}^s(\mathbf{x}_0)$, the difference $w$ solves $(\pa_t^2 - \Delta) w = v^5 - u^5$ with $\pa_\nu w|_{\pa\Omega} = 0$. Applying the finite-speed-of-propagation Strichartz argument of Lemma~\ref{lem:cone_strichartz} backward in time from $t = s$ down to $t = s_0$ (extending $(w(s)|_{D_{\mathbf{x}_0}(s)}, \pa_t w(s)|_{D_{\mathbf{x}_0}(s)})$ at spatial scale $r = |s|$ and using $|v^5 - u^5| \lesssim (|u|^4 + |v|^4)|w|$), we obtain
\begin{align*}
\norm{w}_{L^5((s_0, s); L^{10}(D_{\mathbf{x}_0}(t)))} &\lesssim_{K_0} \left(\int_{D_{\mathbf{x}_0}(s)} e(w(s)) \, d\mathbf{x}\right)^{1/2} + \left(\int_{D_{\mathbf{x}_0}(s)} e(w(s)) \, d\mathbf{x}\right)^{1/6} \\
&+ \Big( \norm{u}_{L^5((s_0, 0); L^{10}(D_{\mathbf{x}_0}(t)))}^4 + \norm{v}_{L^5((s_0, 0); L^{10}(D_{\mathbf{x}_0}(t)))}^4 \Big) \norm{w}_{L^5((s_0, s); L^{10}(D_{\mathbf{x}_0}(t)))}.
\end{align*}
Since both $\norm{u}_{L^5((s_0, 0); L^{10}(D_{\mathbf{x}_0}(t)))}$ and $\norm{v}_{L^5((s_0, 0); L^{10}(D_{\mathbf{x}_0}(t)))}$ vanish as $s_0 \to 0^-$, we may fix $s_0 = s(\mathbf{x}_0) \in [\max(t_1(\mathbf{x}_0), -\delta_0), 0)$ sufficiently close to $0$ so that the coefficient in front of $\norm{w}_{L^5((s_0, s); L^{10}(D_{\mathbf{x}_0}(t)))}$ on the right-hand side is at most $\frac{1}{2}$ for all $s \in (s_0, 0)$. Absorbing this term into the left-hand side gives
\[
\norm{w}_{L^5((s_0, s); L^{10}(D_{\mathbf{x}_0}(t)))} \lesssim_{K_0} \left(\int_{D_{\mathbf{x}_0}(s)} e(w(s)) \, d\mathbf{x}\right)^{1/2} + \left(\int_{D_{\mathbf{x}_0}(s)} e(w(s)) \, d\mathbf{x}\right)^{1/6}, \quad \forall \, s \in (s_0, 0).
\]
Letting $s \to 0^-$ and invoking \eqref{eq:diff_tip_zero} yields $\norm{w}_{L^5((s_0, 0); L^{10}(D_{\mathbf{x}_0}(t)))} = 0$, so $w \equiv 0$ almost everywhere on $C_{s(\mathbf{x}_0)}^0(\mathbf{x}_0)$.

Finally, for each integer $m \geq 1$ with $1/m \leq \delta_0$, define
\[
F_m := \big\{ \mathbf{x}_0 \in \Sigma : w \equiv 0 \text{ almost everywhere on } C_{-1/m}^0(\mathbf{x}_0) \big\}.
\]
By continuity of $w \in C^0([-\delta_0, 0); L^2_{\mathrm{loc}}(\overline{\Omega}))$, each $F_m$ is closed in the compact metric space $\Sigma$, and $\Sigma = \bigcup_{m \ge 1/\delta_0} F_m$. By the Baire category theorem, there exist $m_0 \ge 1/\delta_0$, a point $\mathbf{x}_* \in \Sigma$, and a radius $r_* > 0$ such that $B_g(\mathbf{x}_*, r_*) \cap \Sigma \subset F_{m_0}$.

Fix $t_* \in (-\min(1/m_0, r_*/4), 0)$. We claim that $w \equiv 0$ almost everywhere on $[t_*, 0) \times B_g(\mathbf{x}_*, r_*/2)$. Indeed, it suffices to show that every point $(t_0, \mathbf{z}) \in [t_*, 0) \times B_g(\mathbf{x}_*, r_*/2)$ admits an open neighborhood in $[t_*, 0) \times B_g(\mathbf{x}_*, r_*/2)$ on which $w \equiv 0$ almost everywhere:
\begin{itemize}
\item If $\mathbf{z} \in B_g(\mathbf{x}_*, r_*/2) \cap \Sigma$, then $\mathbf{z} \in F_{m_0}$, so $w \equiv 0$ almost everywhere on $C^0_{-1/m_0}(\mathbf{z})$. Since $-1/m_0 < t_* \le t_0 < 0$, the point $(t_0, \mathbf{z})$ lies in the interior of $C^0_{-1/m_0}(\mathbf{z})$ relative to $[t_*, 0) \times \overline{\Omega}$.
\item If $\mathbf{z} \in B_g(\mathbf{x}_*, r_*/2) \setminus \Sigma$, choose $\mathbf{y} \in \Sigma$ minimizing $d_g(\mathbf{z}, \cdot)$ on the compact set $\Sigma$, and set $d_* := d_g(\mathbf{z}, \mathbf{y}) > 0$. Since $\mathbf{x}_* \in \Sigma$, we have $d_* \le d_g(\mathbf{z}, \mathbf{x}_*) < r_*/2$, so $d_g(\mathbf{y}, \mathbf{x}_*) \le d_g(\mathbf{y}, \mathbf{z}) + d_g(\mathbf{z}, \mathbf{x}_*) < r_*$ and thus $\mathbf{y} \in B_g(\mathbf{x}_*, r_*) \cap \Sigma \subset F_{m_0}$.
\begin{enumerate}
\item If $t_0 \in [t_*, -d_*)$, then $-1/m_0 < t_* \le t_0 < -d_* = -d_g(\mathbf{z}, \mathbf{y})$, so $(t_0, \mathbf{z})$ lies in the interior of $C^0_{-1/m_0}(\mathbf{y})$ relative to $[t_*, 0) \times \overline{\Omega}$, where $w \equiv 0$ almost everywhere because $\mathbf{y} \in F_{m_0}$.
\item If $t_0 \in (-d_*, 0)$, we may choose $\rho \in (0, d_*)$ such that $t_0 > -\rho$ and $\overline{B_g(\mathbf{z}, \rho)} \subset B_g(\mathbf{z}, d_*)$ is disjoint from $\Sigma$. By definition of $\Sigma$, we have $u \in L^5((-T, 0); L^{10}(B_g(\mathbf{z}, \rho)))$, so energy-critical local theory on $C^0_{-\rho}(\mathbf{z})$ ensures that $u$ extends continuously in $H^1 \times L^2$ up to $t = 0$ on $B_g(\mathbf{z}, \rho)$ with trace $(u_0^*, u_1^*) = (v(0), \partial_t v(0))$. Local uniqueness of strong solutions to \eqref{eq:NLW} inside the backward light cone $C^0_{-\rho}(\mathbf{z})$ yields $w \equiv 0$ almost everywhere on $C^0_{-\rho}(\mathbf{z})$, which contains $(t_0, \mathbf{z})$ in its interior relative to $[t_*, 0) \times \overline{\Omega}$. (If $t_0 = -d_*$, then $w \equiv 0$ on a neighborhood of $(-d_*, \mathbf{z})$ follows immediately by continuity of $w \in C^0([-\delta_0, 0); L^2_{\mathrm{loc}}(\overline{\Omega}))$ from the regime $\tau \in (-d_*, 0)$.)
\end{enumerate}
\end{itemize}
Hence $w \equiv 0$ almost everywhere on $[t_*, 0) \times B_g(\mathbf{x}_*, r_*/2)$, and in particular $(w(t_*), \partial_t w(t_*)) = (0,0)$ on $B_g(\mathbf{x}_*, r_*/2)$. By finite speed of propagation for \eqref{eq:NLW}, since $|t_*| < r_*/4$, we obtain $u \equiv v$ on $[t_*, 0) \times B_g(\mathbf{x}_*, r_*/4)$. Consequently,
\[
\|u\|_{L^5((-T,0); L^{10}(B_g(\mathbf{x}_*, r_*/4)))} \le \|u\|_{L^5((-T,t_*); L^{10}(B_g(\mathbf{x}_*, r_*/4)))} + \|v\|_{L^5((t_*,0); L^{10}(B_g(\mathbf{x}_*, r_*/4)))} < +\infty,
\]
contradicting $\mathbf{x}_* \in \Sigma$. Thus $T_+ = +\infty$, and by time reversal $T_- = +\infty$ as well. Energy conservation \eqref{eq:energy} and continuous dependence on initial data follow directly from the local well-posedness theory in \cite{Meas2026Neumann}. This completes the proof of Theorem~\ref{thm:main}.
\end{proof}

\section{Conclusion and Further Study}\label{sec:conclusion}

In this paper, we established large-data global well-posedness for the defocusing, energy-critical quintic nonlinear wave equation with homogeneous Neumann boundary conditions in the three-dimensional Friedlander cylindrical convex model. By combining the derivative-loss-free local-in-time dispersive and Strichartz estimates of \cite{Meas2026Neumann} with localized $L^p$ Neumann elliptic regularity, complex interpolation in fractional Sobolev spaces, truncated light-cone energy-flux decay, and localized Morawetz multiplier estimates tailored to the Friedlander cylindrical operator \eqref{eq:friedlander_op}, we precluded potential energy concentration at backward light-cone vertices and established global-in-time well-posedness in $\mathcal{H}^1_N(\Omega) \times L^2(\Omega)$ for arbitrary finite-energy initial data.

Several natural directions remain open for future investigation:
\begin{enumerate}
    \item \textbf{Robin Boundary Conditions and General Curved Cylindrical Domains:} Extending the linear parametrix of \cite{Meas2026Neumann} and the boundary trace estimates of Section~\ref{sec:morawetz} to general smooth cylindrical convex domains with variable transverse curvature $\kappa(y) > 0$, as well as to homogeneous Robin boundary conditions $\pa_\nu u + \alpha u|_{\pa\Omega} = 0$ ($\alpha \geq 0$). While the microlocal structure of grazing caustics is expected to remain stable (cf.~\cite{ISS2026}), variable transverse curvature introduces $\mathcal{O}(x^2)$ metric perturbations in the Morawetz commutator, and the Robin boundary condition produces lower-order quadratic boundary integrals requiring careful sign and trace control.

    \item \textbf{Global-in-Time Strichartz Estimates and Scattering:} Upgrading the local-in-time global well-posedness of Theorem~\ref{thm:main} to global-in-time space-time bounds $u \in L^5(\R; L^{10}(\Omega))$ and linear scattering as $t \to \pm\infty$ on unbounded, non-trapping cylindrical domains (such as the exterior of a convex cylinder in $\R^3$).

    \item \textbf{Focusing Energy-Critical Quintic Wave Equation:} Investigating the focusing counterpart $(\pa_t^2 - \Delta)u - u^5 = 0$ with Dirichlet or Neumann boundary conditions in 3D cylindrical convex models, and characterizing the sharp dichotomy between global existence/scattering and finite-time blowup below the ground-state energy threshold via concentration-compactness and rigidity arguments.

    \item \textbf{Higher Dimensions and Higher-Order Degenerate Curvature:} Studying energy-critical nonlinear wave equations in higher-dimensional cylindrical models $\Omega \subset \R^d$ ($d \geq 4$) or domains whose boundary curvature vanishes to higher order along degenerate directions, where stronger caustic losses in the Strichartz estimates must be balanced against Morawetz nonconcentration.
\end{enumerate}

\end{document}